\documentclass[12pt,oneside,reqno]{amsart}
\usepackage[a4paper,margin=2.7cm]{geometry}
\usepackage{amsmath,amssymb,amsthm}
\usepackage{enumitem}
\usepackage[dvipsnames]{xcolor}
\usepackage[colorlinks=true,linkcolor=MidnightBlue,citecolor=MidnightBlue,urlcolor=MidnightBlue]{hyperref}

\numberwithin{equation}{section}

\newtheorem{theorem}{Theorem}
\newtheorem{proposition}{Proposition}
\newtheorem{lemma}{Lemma}
\newtheorem{corollary}{Corollary}
\newtheorem{statement}{Statement}
\newtheorem*{subspacethm}{Subspace Theorem}
\newtheorem*{sunitthm}{$S$-unit Theorem}
\theoremstyle{definition}

\newtheorem{example}{Example}

\newcommand{\Q}{\mathbb{Q}}
\newcommand{\Z}{\mathbb{Z}}
\newcommand{\C}{\mathbb{C}}
\newcommand{\R}{\mathbb{R}}
\newcommand{\N}{\mathbb{N}}
\newcommand{\Qbar}{\overline{\mathbb{Q}}}
\newcommand{\PP}{\mathbb{P}}

\newcommand{\bal}{\boldsymbol{\alpha}}
\newcommand{\bbe}{\boldsymbol{\beta}}
\newcommand{\bla}{\boldsymbol{\lambda}}
\newcommand{\bga}{\boldsymbol{\gamma}}
\newcommand{\bxi}{\boldsymbol{\xi}}
\newcommand{\bet}{\boldsymbol{\eta}}
\newcommand{\bp}{\mathbf{p}}
\newcommand{\bc}{\mathbf{c}}
\newcommand{\be}{\mathbf{e}}

\newcommand{\bx}{\mathbf{x}}
\newcommand{\by}{\mathbf{y}}

\newcommand{\Xs}{\mathbf{X}_s}
\newcommand{\Ys}{\mathbf{Y}_s}

\newcommand{\cA}{\mathcal{A}}
\newcommand{\cB}{\mathcal{B}}
\newcommand{\cF}{\mathcal{F}}
\newcommand{\cH}{\mathcal{H}}
\newcommand{\cL}{\mathcal{L}}
\newcommand{\cM}{\mathcal{M}}
\newcommand{\cN}{\mathcal{N}}
\newcommand{\cO}{\mathcal{O}}
\newcommand{\cP}{\mathcal{P}}
\newcommand{\cZ}{\mathcal{Z}}
\newcommand{\OS}{\mathcal{O}_S^{\times}}
\newcommand{\Minf}{M_\infty}
\newcommand{\hphi}{\widehat{\varphi}}
\newcommand{\Jfree}{J^{\mathrm{free}}}
\DeclareMathOperator{\Tr}{Tr}
\DeclareMathOperator{\Nm}{Nm}
\DeclareMathOperator{\id}{id}

\begin{document}

	\title[Simultaneous inhomogeneous approximation with moving targets]{On simultaneous inhomogeneous Diophantine approximation with moving targets}

	\author{Oais Ahmad Bhat$^{1,2}$}
	\newcommand{\affiliation}{
		{\noindent \tiny $^{1}$ Harish-Chandra Research Institute, Chhatnag Road, Jhunsi, Prayagraj (Allahabad) 211019, India. \\ $^{2}$ Homi Bhabha National Institute, Training School Complex, Anushakti Nagar, Mumbai 400094, India.}
		\vspace{1em}
	}


	\begin{abstract}
		Let $\Gamma\subset\Qbar^\times$ be a finitely generated group, let $\alpha_1,\dots,\alpha_r,\beta_1,\dots,\beta_r$ be algebraic numbers and let $\varepsilon>0$. We study the system
		\[
		0<|\alpha_j qu+\beta_j-p_j|<H(u)^{-\varepsilon}\,|q|^{-d/r-\varepsilon}\qquad(1\le j\le r)
		\]
		in $(u,q,p_1,\dots,p_r)\in\Gamma\times\Z^{r+1}$, where $d=[\Q(u):\Q]$ and $H$ is the absolute Weil height. For $r=1$, finiteness was proved by Kumar under additional assumptions. We show by explicit examples that for every $r\ge 2$ the system may have infinitely many solutions, even when $1,\alpha_1,\dots,\alpha_r$ and $1,\beta_1,\dots,\beta_r$ are both linearly independent over $\Q$. We prove finiteness when $1,\beta_1,\dots,\beta_r$ are linearly independent over an explicit number field, and, for $r=1$, as soon as $\beta_1\notin\Q$, which removes the condition $|\alpha_1qu|>1$ from Kumar's Theorem; for $\Gamma\subset\Q^\times$ we determine the obstructions exactly. In the Theorem of Corvaja and Zannier on approximation with moving targets, we replace the condition $|\delta qu|>1$ by the condition $p\neq0$, and we show that the pseudo-Pisot condition can be dropped at the price of a factor $\min\{1,|\delta u|^{-(d-1)}\}$, which is optimal for $d=2$. As applications, $\prod_{n\ge1}\lfloor\alpha^{a_n}\rfloor/\alpha^{a_n}$ is transcendental for every real algebraic $\alpha>1$, Pisot numbers included, whenever $\alpha^{a_n}\notin\Z$ for infinitely many $n$ and $\limsup_n a_{n+1}/(a_1+\dots+a_n)>[\Q(\alpha):\Q]$; this is sharp for quadratic units, and the threshold drops to $1$ under natural further conditions. We also obtain a transcendence criterion for products with rational factors, with an application to products with integer multipliers for every real algebraic base, and a transcendence criterion for several Cantor series at once.
	\end{abstract}
	\maketitle
	\affiliation

	\section{Introduction}

	Throughout, $\Qbar$ denotes the algebraic closure of $\Q$ in $\C$. For $x\in\C$ we put $\|x\|:=\min\{|x-m|:m\in\Z\}$. For $u\in\Qbar$ we write $d(u):=[\Q(u):\Q]$, and $H(u)$ denotes the absolute multiplicative Weil height of $u$ (see Section~\ref{sec:prelim}). A \emph{Pisot number} is a real algebraic integer $\alpha>1$ all of whose conjugates other than $\alpha$ have absolute value smaller than $1$; in particular, every rational integer $\alpha\ge2$ is a Pisot number. Following Corvaja and Zannier~\cite{CZ04}, we call an algebraic number $x$ \emph{pseudo-Pisot} if $|x|>1$, all conjugates of $x$ other than $x$ have absolute value smaller than $1$, and $\Tr_{\Q(x)/\Q}(x)\in\Z$. A pseudo-Pisot number is real, since otherwise its complex conjugate would be a conjugate of the same absolute value, and a rational pseudo-Pisot number is a rational integer. Up to sign, the pseudo-Pisot numbers which are algebraic integers are exactly the Pisot numbers.

	The Theorem of Roth~\cite{Ro} was generalised by Ridout~\cite{Ri}, Schmidt~\cite{Sc1,Sc2} and Schlickewei~\cite{Schl}. The most general of these results, the Subspace Theorem, has a remarkable range of applications, for instance to $S$-unit equations~\cite{Ev,EG} and to the expansions of algebraic numbers~\cite{AB}; see~\cite{Bi,CZ18,Za}. A classical example is the distribution modulo one of the powers of a real number~\cite{Bu}. Mahler~\cite{Ma} used Ridout's Theorem to show that if $a/b>1$ is a rational number which is not an integer and $0<c<1$, then $\|(a/b)^n\|>c^n$ for all sufficiently large $n$, and he asked for which algebraic numbers a similar statement holds. Corvaja and Zannier~\cite{CZ04} showed that if $\alpha>1$ is a real algebraic number such that $\|\alpha^n\|<c^n$ for infinitely many $n$, for some $0<c<1$, then some power of $\alpha$ is a Pisot number; their method also answered a question of Mend\`es France on the period length of the continued fraction of $\alpha^n$ for real quadratic $\alpha$.

	Both results follow from a Theorem on rational approximation with \emph{moving targets}~\cite[Main Theorem]{CZ04}: if $\Gamma\subset\Qbar^\times$ is a finitely generated group, $\delta\in\Qbar^\times$ and $\varepsilon>0$, then there are only finitely many $(u,q)\in\Gamma\times\Z$ such that $|\delta qu|>1$, $\delta qu$ is not pseudo-Pisot, and
	\begin{equation}\label{eq:CZ}
		0<\|\delta qu\|<H(u)^{-\varepsilon}\,|q|^{-d(u)-\varepsilon}.
	\end{equation}
	We refer to this statement as \emph{the Theorem of Corvaja and Zannier}.

	This Theorem has been extended to linear combinations of powers~\cite{KMN,KP} and of $S$-units~\cite{NKR}, and it has been applied to the period lengths of continued fractions of linear recurrences~\cite{KSS}; see also~\cite{AKK,Ku2}. Kumar and Thangadurai~\cite{KT} proved a simultaneous version: if $\alpha_1,\dots,\alpha_r\in\Qbar^\times$ are linearly independent over $\Q$, then only finitely many $(u,q,p_1,\dots,p_r)\in\Gamma\times\Z^{r+1}$ satisfy $|\alpha_iqu|>1$ and $\alpha_iqu$ is not pseudo-Pisot for some $i$, and $0<|\alpha_jqu-p_j|<H(u)^{-\varepsilon}|q|^{-d(u)/r-\varepsilon}$ for all $j$. Kumar~\cite{Ku} proved an inhomogeneous analogue of the Theorem of Corvaja and Zannier, in which $\|\delta qu\|$ is replaced by $|\delta qu+\beta-p|$ for a fixed algebraic irrational number~$\beta$, and in which no Pisot-type exception occurs.

	Such results lead to transcendence criteria for lacunary series~\cite{CZ02} and for infinite sums and products~\cite{CH,HKPS,KM,KP,La}. A typical example is $\prod_{n\ge1}\lfloor\alpha^{a_n}\rfloor/\alpha^{a_n}$. Corvaja and Han\v{c}l~\cite{CH} proved that this product is transcendental if $\alpha>1$ is a real algebraic number no power of which is a Pisot number and $\liminf_n a_{n+1}/a_n>2$, and they showed that the Pisot condition cannot simply be omitted. Variants with integer multipliers are due to Han\v{c}l, Kolouch, Pulcerov\'a and \v{S}t\v{e}pni\v{c}ka~\cite{HKPS} and to Kumar and Prasad~\cite{KP}. In all these results the Pisot case is either excluded or requires arithmetic conditions on the exponents~$a_n$.

	\subsection*{The problem}
	The following statement is the inhomogeneous analogue of the Theorem of Kumar and Thangadurai, and the simultaneous analogue of Kumar's Theorem~\cite[Theorem~1.1]{Ku}.

	\begin{statement}\label{prblm}
		Let $\Gamma\subset\Qbar^\times$ be a finitely generated group, let $\alpha_1,\dots,\alpha_r\in\Qbar^\times$ be linearly independent over $\Q$, let $\beta_1,\dots,\beta_r$ be algebraic irrational numbers, and let $\varepsilon>0$. Then there are only finitely many tuples $(u,q,p_1,\dots,p_r)\in\Gamma\times\Z^{r+1}$ such that $|\alpha_iqu|>1$ for some $i$ and
		\begin{equation}\label{eq:main}
			0<|\alpha_jqu+\beta_j-p_j|<\frac{1}{H(u)^{\varepsilon}\,|q|^{d(u)/r+\varepsilon}}\qquad(1\le j\le r).
		\end{equation}
	\end{statement}

	For $r=1$, Statement~\ref{prblm} is essentially~\cite[Theorem~1.1]{Ku}. The aim of this paper is to determine to what extent it survives for $r\ge2$, and to study the Theorem of Corvaja and Zannier without its size condition $|\delta qu|>1$ and without its pseudo-Pisot condition. Our first result shows that Statement~\ref{prblm} fails for every $r\ge2$.

	\begin{theorem}\label{thm:counter}
		In each of the following situations, the hypotheses of Statement~\ref{prblm} are satisfied, but~\eqref{eq:main} has infinitely many solutions with $|\alpha_iqu|>1$ for some $i$.
		\begin{enumerate}[label=\textup{(\roman*)}]
			\item Let $r=2$, $\alpha_1=\sqrt2$, $\alpha_2=1+\sqrt2$ and $\beta_1=\beta_2=1/\sqrt2$. For $n\ge1$ define integers $x_n,y_n$ by $x_n+y_n\sqrt2=(1+\sqrt2)^{2n+1}$. Then $x_n$ is odd, and with $q_n:=(x_n-1)/2$ the tuples
			\[
			(u,q,p_1,p_2)=(1,\,q_n,\,y_n,\,y_n+q_n)\qquad(n\ge1)
			\]
			satisfy $|\alpha_1q_nu|>1$ and~\eqref{eq:main} for every $\varepsilon\in(0,1/2]$. Since $1\in\Gamma$, Statement~\ref{prblm} fails for $r=2$, for every finitely generated group $\Gamma$ and every $\varepsilon\in(0,1/2]$.
			\item Let $r\ge2$, let $\ell_1,\dots,\ell_r$ be distinct prime numbers different from $5$, and let $\Gamma=2^{\Z}=\{2^n:n\in\Z\}$, $\alpha_j=\sqrt{\ell_j}$ and $\beta_j=\sqrt{5\ell_j}$ $(1\le j\le r)$. Let $q_n$ be the integer nearest to $-\sqrt5\cdot2^n$, and let $0<\varepsilon<(r-1)/(2r)$. Then for all sufficiently large $n$ the tuple
			\[
			(u,q,p_1,\dots,p_r)=(2^{-n},\,q_n,\,0,\dots,0)
			\]
			satisfies $|\alpha_iq_nu|>1$ for all $i$ and~\eqref{eq:main}. Here $1,\alpha_1,\dots,\alpha_r$ are linearly independent over $\Q$, and so are $1,\beta_1,\dots,\beta_r$.
		\end{enumerate}
	\end{theorem}

	For $r=2$ and $(\ell_1,\ell_2)=(2,3)$, part~(ii) concerns $(\alpha_1,\alpha_2)=(\sqrt2,\sqrt3)$ and $(\beta_1,\beta_2)=(\sqrt{10},\sqrt{15})$.

	We now give the correct form of Statement~\ref{prblm}. For a finitely generated group $\Gamma\subset\Qbar^\times$ we denote by $L$ the Galois closure of $\Q(\Gamma)$ over $\Q$, and for $\alpha_1,\dots,\alpha_r\in\Qbar$ we put $L_{\bal}:=L(\alpha_1,\dots,\alpha_r)$.

	\begin{theorem}\label{thm:A}
		Let $\Gamma\subset\Qbar^\times$ be a finitely generated group, let $\alpha_1,\dots,\alpha_r,\beta_1,\dots,\beta_r\in\Qbar$ and let $\varepsilon>0$. Suppose that one of the following conditions holds:
		\begin{enumerate}[label=\textup{(\alph*)}]
			\item $r=1$ and $\beta_1\notin\Q$;
			\item $1,\beta_1,\dots,\beta_r$ are linearly independent over $L_{\bal}$.
		\end{enumerate}
		Then there are only finitely many tuples $(u,q,p_1,\dots,p_r)\in\Gamma\times(\Z\setminus\{0\})\times\Z^r$ satisfying~\eqref{eq:main}.
	\end{theorem}

	For $r=1$, Theorem~\ref{thm:A} removes from Kumar's Theorem the condition $|\alpha_1qu|>1$. If $\Gamma$ consists of rational numbers, then $d(u)=1$ for all $u\in\Gamma$, and the obstructions can be determined exactly.

	\begin{theorem}\label{thm:B}
		Let $\Gamma\subset\Q^\times$ be a finitely generated group, let $\alpha_1,\dots,\alpha_r,\beta_1,\dots,\beta_r\in\Qbar$ and let $\varepsilon>0$. Assume:
		\begin{enumerate}[label=\textup{(B\arabic*)}]
			\item $1,\alpha_1,\dots,\alpha_r$ are linearly independent over $\Q$, or $1,\beta_1,\dots,\beta_r$ are linearly independent over $\Q$;
			\item if $r\ge2$, there is no real number $x_0$ such that $\alpha_jx_0+\beta_j\in\Z$ for all $j$; if $r=1$, then $\beta_1\notin\Z$.
		\end{enumerate}
		Then there are only finitely many $(u,q,p_1,\dots,p_r)\in\Gamma\times(\Z\setminus\{0\})\times\Z^r$ with
		\begin{equation}\label{eq:mainQ}
			0<|\alpha_jqu+\beta_j-p_j|<\frac{1}{H(u)^{\varepsilon}\,|q|^{1/r+\varepsilon}}\qquad(1\le j\le r).
		\end{equation}
		If $\Gamma\subset\{\pm1\}$, condition~\textup{(B2)} is not needed.
	\end{theorem}

	For $\Gamma=2^{\Z}$, the tuples of Theorem~\ref{thm:counter}\,(i) violate condition~(B1), and those of Theorem~\ref{thm:counter}\,(ii) violate condition~(B2), since $x_0=-\sqrt5$ satisfies $\alpha_jx_0+\beta_j=0$ for all $j$. Thus, for $\Gamma\subset\Q^\times$, these two obstructions are the only ones. Theorem~\ref{thm:A} also gives a transcendence criterion.

	\begin{theorem}\label{thm:transc}
		Let $\vartheta\in\Qbar^\times$ be not a root of unity, put $\Delta:=[\Q(\vartheta):\Q]$, and let $L$ be the Galois closure of $\Q(\vartheta)$ over $\Q$. Let $\alpha_1,\dots,\alpha_r\in\C$, $\beta_1,\dots,\beta_r\in\Qbar$ and $\varepsilon>0$, and suppose that there are infinitely many $(n,q,p_1,\dots,p_r)\in\Z\times(\Z\setminus\{0\})\times\Z^r$ with
		\[
		0<|\alpha_jq\vartheta^n+\beta_j-p_j|<\frac{1}{H(\vartheta^n)^{\varepsilon}\,|q|^{\Delta/r+\varepsilon}}\qquad(1\le j\le r).
		\]
		\begin{enumerate}[label=\textup{(\roman*)}]
			\item If $r=1$ and $\beta_1\notin\Q$, then $\alpha_1$ is transcendental.
			\item If $\alpha_1,\dots,\alpha_r$ are algebraic, then $1,\beta_1,\dots,\beta_r$ are linearly dependent over $L(\alpha_1,\dots,\alpha_r)$.
		\end{enumerate}
	\end{theorem}

	\subsection*{The theorem of Corvaja and Zannier}
	The next two Theorems give alternative forms of the Theorem of Corvaja and Zannier. The first replaces the condition $|\delta qu|>1$ by the condition $p\neq0$, where $p$ is the approximating integer, and is equivalent to the original Theorem. The second drops the pseudo-Pisot condition, at the price of the factor $\min\{1,|\delta u|^{-(d(u)-1)}\}$, which is optimal when $d(u)=2$.

	\begin{theorem}\label{thm:C}
		Let $\Gamma\subset\Qbar^\times$ be a finitely generated group, let $\delta\in\Qbar^\times$ and $\varepsilon>0$. Then there are only finitely many $(u,q,p)\in\Gamma\times(\Z\setminus\{0\})\times\Z$ such that $p\neq0$, $\delta qu$ is not pseudo-Pisot, and
		\begin{equation}\label{eq:CZp}
			0<|\delta qu-p|<H(u)^{-\varepsilon}\,|q|^{-d(u)-\varepsilon}.
		\end{equation}
	\end{theorem}

	\begin{theorem}\label{thm:E}
		Let $\Gamma\subset\Qbar^\times$ be a finitely generated group, let $\delta\in\Qbar^\times$ and $\varepsilon>0$. Then there are only finitely many $(u,q,p)\in\Gamma\times(\Z\setminus\{0\})\times(\Z\setminus\{0\})$ such that
		\begin{equation}\label{eq:E}
			0<|\delta qu-p|<H(u)^{-\varepsilon}\,|q|^{-d(u)-\varepsilon}\cdot\min\bigl\{1,\;|\delta u|^{-(d(u)-1)}\bigr\}.
		\end{equation}
	\end{theorem}
    
	\begin{theorem}\label{thm:F}
		Let $\Gamma\subset\Qbar^\times$ be a finitely generated group, let $\theta\in\C\setminus\{0\}$ and $\varepsilon>0$. Suppose that infinitely many distinct triples $(w,A,B)\in\Gamma\times(\Z\setminus\{0\})\times(\Z\setminus\{0\})$ satisfy
		\begin{equation}\label{eq:F}
			0<\Bigl|\theta-\frac AB\,w\Bigr|<H(w)^{-\varepsilon}\,|AB|^{-1}\max\{|A|,|B|\}^{-(d(w)-1)-\varepsilon}.
		\end{equation}
		Then $\theta$ is transcendental.
	\end{theorem}

	\subsection*{Applications to infinite products and Cantor series}
	For a finitely generated group $\Gamma\subset\Qbar^\times$ we put $d_\Gamma:=\max\{d(u):u\in\Gamma\}$; for a sequence $(a_n)_{n\ge1}$ of positive integers we put $s_N:=a_1+\dots+a_N$; and for an algebraic number $\alpha$ we put $d_\alpha:=[\Q(\alpha):\Q]$.

     For a real algebraic number $\alpha>1$ we put $\nu(\alpha):=\min\{n\ge1:\alpha^n\text{ is a Pisot number}\}\in\N\cup\{\infty\}$. 

	\begin{corollary}\label{thm:G}
		Let $\Gamma\subset\Qbar^\times$ be a finitely generated group, let $(u_n)_{n\ge1}$ be a sequence in $\Gamma$ and $(r_n)_{n\ge1}$ a sequence in $\Q^\times$ with $\displaystyle\sum_n|r_n/u_n-1|<\infty$, so that
		\[
		\theta:=\prod_{n=1}^\infty\frac{r_n}{u_n}
		\]
		converges and $\theta\neq0$. For $N\ge1$ write $r_1\cdots r_N=A_N/Q_N$ with $A_N,Q_N\in\Z\setminus\{0\}$, and put $U_N:=u_1\cdots u_N$ and $T_N:=\displaystyle\prod_{n>N}r_n/u_n$. If for some $\varepsilon>0$ there are infinitely many $N$ with
		\begin{equation}\label{eq:G}
			0<|T_N-1|<H(U_N)^{-\varepsilon}\,|A_NQ_N|^{-1}\max\{|A_N|,|Q_N|\}^{-(d_\Gamma-1)-\varepsilon},
		\end{equation}
		then $\theta$ is transcendental.
	\end{corollary}

	\begin{corollary}\label{thm:D}
		Let $\alpha>1$ be a real algebraic number and let $(a_n)_{n\ge1}$ be a strictly increasing sequence of positive integers such that $\alpha^{a_n}\notin\Z$ for infinitely many $n$. If
		\begin{equation}\label{eq:growthD}
			\limsup_{N\to\infty}\frac{a_{N+1}}{s_N}>d_\alpha,
		\end{equation}
		then $\displaystyle\prod_{n\ge1}\lfloor\alpha^{a_n}\rfloor/\alpha^{a_n}$ is transcendental. If $\alpha$ is a quadratic unit, the constant $d_\alpha=2$ in~\eqref{eq:growthD} cannot be replaced by any smaller number.
	\end{corollary}

    \begin{corollary}\label{thm:Dthreshold}
		Let $\alpha>1$ be a real algebraic number and $(a_n)_{n\ge1}$ a strictly increasing sequence of positive integers such that $\alpha^{a_n}\notin\Z$ for infinitely many $n$, and put $\theta:=\prod_{n\ge1}\lfloor\alpha^{a_n}\rfloor/\alpha^{a_n}$. Suppose that for some $\eta>0$ the set $\cN:=\{N\ge1:a_{N+1}\ge(1+\eta)s_N\}$ is infinite and, if $\nu(\alpha)<\infty$, that there is no $h\in\Z$ with $s_N\equiv h\pmod{\nu(\alpha)}$ for all but finitely many $N\in\cN$. Then $\theta$ is transcendental. In particular, $\theta$ is transcendental if no power of $\alpha$ is a Pisot number and $\limsup_{N\to\infty}a_{N+1}/s_N>1$.
	\end{corollary}

    \begin{corollary}\label{thm:multipliers}
		Let $\alpha>1$ be a real algebraic number, let $(a_n)_{n\ge1}$ be a strictly increasing sequence of positive integers and $(b_n)_{n\ge1}$ a non-decreasing sequence of positive integers, and put $B_n:=b_n\alpha^{a_n}$ and $Q_N:=b_1\cdots b_N$. Assume that $B_n\notin\Z$ for infinitely many $n$, and that for some $\eta>0$ and infinitely many $N$
		\begin{equation}\label{eq:mult}
			B_{N+1}\ge Q_N^{\,d_\alpha+1+\eta}\,\alpha^{(d_\alpha+\eta)s_N}.
		\end{equation}
		Then $\displaystyle\prod_{n\ge1}\frac{\lfloor B_n\rfloor}{B_n}$ is transcendental.
	\end{corollary}
    \begin{corollary}\label{cor:cantor}
		Let $x_1,\dots,x_r$ be algebraic numbers in $(0,1)$ such that $1,x_1,\dots,x_r$ are linearly independent over $\Q$. Let $(R_n)_{n\ge1}$ be integers with $R_n\ge2$, put $W_0:=1$, $W_N:=R_1\cdots R_N$, and
		\[
		\theta_j:=\sum_{n\ge1}\frac{\lfloor R_nx_j\rfloor}{W_n}\qquad(1\le j\le r).
		\]
		If $R_{N+1}\ge W_N^{1/r+\eta}$ for some $\eta>0$ and infinitely many $N$, then at least one of $\theta_1,\dots,\theta_r$ is transcendental.
	\end{corollary}

\subsection*{Comparison with earlier results}
     For $r=1$, Theorem~\ref{thm:A} contains Kumar's Theorem~\cite[Theorem~1.1]{Ku}: it removes the condition $|\alpha_1qu|>1$, and it allows non-real $\beta_1$. For every $r\ge2$,  Theorem~\ref{thm:A}, and Theorems~\ref{thm:B} replaces Statement~\ref{prblm}, which fails by Theorem~\ref{thm:counter}; for $\Gamma\subset\Q^\times$ we show that the two obstructions exhibited in Theorem~\ref{thm:counter} are the only ones. Theorem~\ref{thm:transc} is an inhomogeneous analogue of~\cite[Corollary~1.1]{KT}, which assumes that $\vartheta$ has a conjugate $\vartheta^*$ with $|\vartheta^*|>|\vartheta|>1$; in Theorem~\ref{thm:transc} it suffices that $\vartheta$ is not a root of unity.

      Theorem~\ref{thm:C} is equivalent to the Theorem of Corvaja and Zannier, and Theorem~\ref{thm:E} is deduced from it; the new content of Theorem~\ref{thm:E} is the explicit price for dropping the pseudo-Pisot condition, which is optimal for $d(u)=2$ by Proposition~\ref{prop:kappa}. For applications, the condition $p\neq0$ in Theorem~\ref{thm:C} is more convenient than the condition $|\delta qu|>1$. It is preserved when an approximation $\delta qu\approx p$ is inverted to $\delta^{-1}pu^{-1}\approx q$, since then $q\neq0$ plays the role of $p$, whereas $|\delta^{-1}pu^{-1}|>1$ may fail, for instance when $q=\pm1$; this inversion is the key step in the proof of Theorem~\ref{thm:E}. Similarly, in Theorem~\ref{thm:F} and Corollary~\ref{thm:G} the approximating integers are non-zero by hypothesis, while the size of $|\delta qu|$ is not controlled. Theorem~\ref{thm:F} is related to two earlier results. For
      $\Gamma=\langle\alpha\rangle$ with a real algebraic number $\alpha>1$, it is a
      criterion of the same kind as~\cite[Theorem~2]{HKPS}. It requires a closer
      approximation, but it needs no assumption on the conjugates of $\alpha$,
      whereas~\cite[Theorem~2]{HKPS} requires a conjugate $\alpha^*$ with
      $\alpha\neq|\alpha^*|>1$. Levesque and Waldschmidt~\cite[Theorem~3]{LW}
      considered approximations $p\eta/q$ to a fixed algebraic number, where
      $\eta$ runs through the units of a number field; Theorem~\ref{thm:F}
      allows $\eta$ to run through an arbitrary finitely generated group
      $\Gamma\subset\Qbar^\times$.

       The transcendence results of~\cite[Theorems~1 and~2]{CH}, \cite[Theorem~3]{HKPS} and~\cite[Theorem~6.1]{KP} for $\prod_n\lfloor\alpha^{a_n}\rfloor/\alpha^{a_n}$ and its variants with integer multipliers either exclude bases some power of which is a Pisot number, or impose arithmetic conditions on $(a_n)$ which exclude $a_n=k^n$. Corollary~\ref{thm:D} needs neither, and its threshold $d_\alpha$ is sharp for quadratic units. This is shown by Proposition~\ref{prop:sharp}, which extends~\cite[Theorem~3]{CH}; the latter is the case $N_0=1$, $a_1=1$ and $\alpha\alpha'=1$ of Proposition~\ref{prop:sharp}. For bases no power of which is a Pisot number, the growth conditions of~\cite{CH,HKPS} are weaker than~\eqref{eq:growthD}, and Corollary~\ref{thm:Dthreshold} closes this gap. It contains~\cite[Theorem~1]{CH} and~\cite[Theorem~3]{HKPS}, whose hypotheses imply $\nu(\alpha)=\infty$ and, by~\cite[Lemma~1]{HKPS}, $\limsup_Na_{N+1}/s_N>1$. It also applies when some power of $\alpha$ is a Pisot number, under a congruence condition which, by Example~\ref{ex:sqrtgamma}, cannot be omitted.

       Corollary~\ref{thm:multipliers} holds for every real algebraic base. The corresponding results of~\cite{HKPS,KP} do not apply to Pisot numbers, and~\cite[Theorems~5--7]{HKPS} also exclude bases such as $\sqrt2$, since they assume that $\alpha$ has a conjugate $\alpha^*$ with $\alpha\neq|\alpha^*|>1$. Corollary~\ref{thm:multipliers} applies, for instance, to the Pisot number $(1+\sqrt5)/2$ and to $\sqrt2$; see the examples following its proof. It also settles the case $k=4$ of~\cite[Theorem~1]{HKPS}, which states that
     \[
       \prod_{n\ge1}\frac{\lfloor n(\sqrt5+1)^{k^n}\rfloor}{n(\sqrt5+1)^{k^n}}
     \]
     is transcendental for $k>4$ and leaves the cases $k=2$, $3$ and~$4$ open.

     Corollary~\ref{cor:cantor}, unlike the criteria of Kumar and Mance~\cite[Theorem~1.4]{KM} and of Kumar~\cite[Theorem~1.4]{Ku3}, has no linear-dependence alternative. Laursen~\cite{La} obtains transcendence criteria, also via the Subspace Theorem, for rapidly converging products whose factors have the form $1+b_n/(a_nc_n)$ with algebraic numbers $a_n,b_n$ and positive integers $c_n$.

    \subsection*{Organisation}
    Section~\ref{sec:prelim} collects facts on heights and the Subspace Theorem.
	Section~\ref{sec:proofsAB} proves Theorems~\ref{thm:counter}--\ref{thm:transc}; the main tool is Proposition~\ref{prop:dichotomy}. Section~\ref{sec:proofsCE} proves Theorems~\ref{thm:C}--\ref{thm:F}, and shows that the price in Theorem~\ref{thm:E} is optimal for $d(u)=2$. Section~\ref{sec:apps} proves Corollaries~\ref{thm:G}--\ref{cor:cantor}.

\section{Preliminaries}\label{sec:prelim}
\subsection{Absolute values and heights}\label{ss:heights}
	Let $K\subset\C$ be a finite Galois extension of $\Q$ with group $G$, let $M_K$ be its set of places and $\Minf\subset M_K$ the set of archimedean places. For $v\in M_K$ lying above $p\in\{\infty\}\cup\{\text{primes}\}$ we put
	\[
	|x|_v:=|\Nm_{K_v/\Q_p}(x)|_p^{1/[K:\Q]}\qquad(x\in K).
	\]
	Then the product formula $\prod_{v\in M_K}|x|_v=1$ holds for $x\in K^\times$, and $\prod_{v\in\Minf}|x|_v=|x|$ for $x\in\Q$. For $v\in\Minf$ let $n_v:=[K_v:\R]$, and fix an embedding $K\hookrightarrow\C$ which induces $v$. Since $K\subset\C$ is Galois over $\Q$, this embedding is an element of $G$; we denote its inverse by $\psi_v\in G$. Then $|x|_v=|\psi_v^{-1}(x)|^{n_v/[K:\Q]}$ for $x\in K$, and since $\sum_{v\in\Minf}n_v=[K:\Q]$, we obtain
	\begin{equation}\label{eq:psiv}
		|\psi_v(x)|_v=|x|^{n_v/[K:\Q]}\quad(x\in K),\qquad\text{hence}\qquad\prod_{v\in\Minf}|\psi_v(x)|_v=|x|.
	\end{equation}

	The absolute Weil height of $x\in K$ is $H(x):=\prod_{v\in M_K}\max\{1,|x|_v\}$; it does not depend on the choice of $K$. For $\bx=(x_1,\dots,x_n)\in K^n\setminus\{0\}$ we put $\|\bx\|_v:=\max_i|x_i|_v$ and $H(\bx):=\prod_{v\in M_K}\|\bx\|_v$. By the product formula, $H(c\bx)=H(\bx)$ for $c\in K^\times$, so that $H$ is defined on $\PP^{n-1}(K)$. We use the elementary properties $H(xy)\le H(x)H(y)$, $H(x^k)=H(x)^{|k|}$ for $x\neq0$ and $k\in\Z$, and $H(\tau(x))=H(x)$ for $\tau\in G$, as well as Northcott's Theorem: for every $c>0$ there are only finitely many $x\in K$, and only finitely many points of $\PP^{n-1}(K)$, of height at most $c$. Finally, for $x\in\Qbar$ and $\sigma\colon\Q(x)\hookrightarrow\C$ we have
	\begin{equation}\label{eq:conjbound}
		|\sigma(x)|\le H(x)^{d(x)}
	\end{equation}
	indeed, if $a_0\ge1$ is the leading coefficient of the minimal polynomial of $x$ over $\Z$ and $x_1,\dots,x_{d(x)}$ are the conjugates of $x$, then $H(x)^{d(x)}=a_0\prod_i\max\{1,|x_i|\}$.

	For $\tau\in G$ and $v\in M_K$ let $v^\tau$ be the place of $K$ with $|x|_{v^\tau}=|\tau(x)|_v$ for $x\in K$; then $(v^\tau)^{\tau'}=v^{\tau\tau'}$. A set $S\subset M_K$ is called \emph{$G$-stable} if $v^\tau\in S$ for all $v\in S$ and $\tau\in G$. Let $S$ be a finite $G$-stable set containing $\Minf$. If $v\notin S$, then $v^\tau\notin S$ for every $\tau\in G$, since otherwise $v=(v^\tau)^{\tau^{-1}}\in S$. Hence the group $\OS:=\{x\in K:|x|_v=1\text{ for all }v\notin S\}$ of $S$-units satisfies $\tau(\OS)=\OS$ for every $\tau\in G$. Moreover, as $G$ acts transitively on the places above a given prime number $p$, the set $S$ contains either all places above $p$ or none of them; in the first case we say that $p$ \emph{lies below} $S$. An element $x\in K$ with $|x|_v\le1$ for all $v\notin S$ is called \emph{$S$-integral}; a rational number is $S$-integral if and only if its denominator is composed of primes lying below $S$.

	\subsection{The Subspace Theorem and \texorpdfstring{$S$}{S}-unit equations}\label{ss:subspace}
	Let $S\subset M_K$ be a finite set containing $\Minf$. We use the Subspace Theorem in the following form.

	\begin{subspacethm}
		Let $W\subset K^N$ be a subspace of dimension $m\ge2$, and for $v\in S$ let $f_{v,1},\dots,f_{v,m}$ be linear forms on $K^N$ with coefficients in $K$ whose restrictions to $W$ are linearly independent. Then for every $\delta>0$ the points $\bx\in W\setminus\{0\}$ with
		\[
		\prod_{v\in S}\prod_{j=1}^m\frac{|f_{v,j}(\bx)|_v}{\|\bx\|_v}\le H(\bx)^{-m-\delta}
		\]
		lie in finitely many proper subspaces of $W$.
	\end{subspacethm}

	For $W=K^N$ this is the Subspace Theorem of Schmidt and Schlickewei in the form given in~\cite[Chapter~7]{BG}; see also~\cite{Sc2,Schl}. The general case follows by applying the case $W=K^m$ to the forms $\by\mapsto f_{v,j}(\sum_ky_kb_k)$ on $K^m$, where $b_1,\dots,b_m$ is a basis of $W$. Indeed, for every $v$ the quotient $\|\sum_ky_kb_k\|_v/\|\by\|_v$ is bounded above and below by positive constants, which are equal to $1$ for all but finitely many $v$. Hence the passage from $\by$ to $\sum_ky_kb_k$ changes the left-hand side of the inequality and the height only by bounded factors. These factors can be absorbed by replacing $\delta$ by $\delta/2$ for points of large height, while by Northcott's Theorem the points of bounded height lie on finitely many lines, which are proper subspaces as $m\ge2$.

	We also use the following Theorem of Evertse~\cite{Ev} and of van der Poorten and Schlickewei~\cite{PS}.

	\begin{sunitthm}
		Let $n\ge2$ and $c_1,\dots,c_n\in K^\times$. The equation $c_1x_1+\dots+c_nx_n=0$ has only finitely many solutions $(x_1:\dots:x_n)\in\PP^{n-1}(K)$ with $x_1,\dots,x_n\in\OS$ and no vanishing subsum.
	\end{sunitthm}

	\begin{lemma}\label{lem:sunit}
		Let $c_1,\dots,c_n\in K^\times$ and let $(\by^{(s)})_{s\in\Sigma}$ be an infinite family in $(\OS)^n$.
		\begin{enumerate}[label=\textup{(\alph*)}]
			\item If $n\ge2$ and $\sum_ic_iy^{(s)}_i=0$ for all $s\in\Sigma$, then there are $i\neq i'$ such that $y^{(s)}_i/y^{(s)}_{i'}$ is constant on an infinite subset of $\Sigma$.
			\item If $n\ge1$ and $\sum_ic_iy^{(s)}_i=c_0$ for all $s\in\Sigma$, where $c_0\in K^\times$, then some $y^{(s)}_i$ is constant on an infinite subset of $\Sigma$.
		\end{enumerate}
	\end{lemma}

	\begin{proof}
		(a) Let $s\in\Sigma$. Starting from the partition of $\{1,\dots,n\}$ into one block and splitting a block into two blocks with vanishing sums as long as this is possible, we obtain a partition of $\{1,\dots,n\}$ into blocks $B$ such that $\sum_{i\in B}c_iy^{(s)}_i=0$ and no non-empty proper subsum of this sum vanishes. Since there are only finitely many partitions of $\{1,\dots,n\}$, we may pass to an infinite subset of $\Sigma$ on which this partition is the same for all $s$. Every block has at least two elements, as $c_iy^{(s)}_i\neq0$. Choose a block $B$ and $i\neq i'$ in $B$. By the $S$-unit Theorem applied to the equation $\sum_{j\in B}c_jx_j=0$, the point $(y^{(s)}_j)_{j\in B}$ of $\PP^{|B|-1}(K)$ takes only finitely many values. Hence the ratio $y^{(s)}_i/y^{(s)}_{i'}$ takes only finitely many values, and it is constant on an infinite subset of $\Sigma$.

		(b) Put $y^{(s)}_0:=1\in\OS$. Then $-c_0y^{(s)}_0+\sum_{i=1}^nc_iy^{(s)}_i=0$ for all $s$, and, as in~(a), we may assume that the corresponding partition of $\{0,1,\dots,n\}$ does not depend on $s$. The block $B$ containing $0$ has at least two elements, as $c_0\neq0$; let $i\in B\setminus\{0\}$. By the $S$-unit Theorem, the ratio $y^{(s)}_i/y^{(s)}_0=y^{(s)}_i$ takes only finitely many values, so it is constant on an infinite subset of $\Sigma$.
	\end{proof}

	\subsection{The setting}\label{ss:setting}
	Theorems~\ref{thm:A} and~\ref{thm:B} are proved in the following setting.

		We fix a finite Galois extension $K\subset\C$ of $\Q$ with Galois group $G$, the elements $\psi_v$ $(v\in\Minf)$ of~\S\ref{ss:heights}, a finite $G$-stable set $S\subset M_K$ containing $\Minf$, a subfield $F\subset K$ of degree $d$ with embeddings $\sigma_1=\id_F,\sigma_2,\dots,\sigma_d\colon F\hookrightarrow K$, vectors $\bla,\bbe\in K^r$ with $r\ge1$, and real numbers $C>0$, $\varepsilon>0$ and $D\ge d$. For $(w,q,\bp)\in F\times\Z\times\Z^r$ we put
		\[
		\eta_j(w,q,\bp):=\lambda_jqw+\beta_j-p_j\qquad(1\le j\le r),
		\]
		and we let $\cA=\cA(F,\bla,\bbe,C,\varepsilon,D)$ be the set of all $(w,q,\bp)\in(\OS\cap F)\times(\Z\setminus\{0\})\times\Z^r$ with
		\begin{equation}\label{eq:setting}
			0<|\eta_j(w,q,\bp)|<C\,H(w)^{-\varepsilon}\,|q|^{-D/r-\varepsilon}\qquad(1\le j\le r).
		\end{equation}
		For $s=(w,q,\bp)\in\cA$ we write $\bet(s):=(\eta_1(s),\dots,\eta_r(s))$ and $\cH(s):=H(w)|q|\ge1$.

	Every $\sigma_i$ is the restriction to $F$ of an element of $G$. Since $S$ is $G$-stable, it follows that $\sigma_i(w)\in\OS$ for $w\in\OS\cap F$ and $1\le i\le d$.

	\section{Proofs of Theorems~\ref{thm:counter} to   \ref{thm:transc}}\label{sec:proofsAB}
	
	\begin{proof}[Proof of Theorem~\ref{thm:counter}]
		(i) Since $\Nm_{\Q(\sqrt2)/\Q}(1+\sqrt2)=-1$, we have $x_n^2-2y_n^2=(-1)^{2n+1}=-1$. Hence $x_n^2=2y_n^2-1$ is odd, so $x_n$ is odd and $q_n\in\Z$; moreover $x_n\ge x_1=7$, so that $q_n\ge3$, and $q_n$ is strictly increasing in $n$. Put $\theta_n:=x_n-y_n\sqrt2=(1-\sqrt2)^{2n+1}$. As $2q_n+1=x_n$, $\alpha_2=\alpha_1+1$ and $\beta_2=\beta_1$, we have
		\begin{align*}
			\alpha_1q_n+\beta_1-y_n&=\frac{2q_n+1}{\sqrt2}-y_n=\frac{x_n-y_n\sqrt2}{\sqrt2}=\frac{\theta_n}{\sqrt2},\\
			\alpha_2q_n+\beta_2-(y_n+q_n)&=\alpha_1q_n+\beta_1-y_n=\frac{\theta_n}{\sqrt2},
		\end{align*}
		and $\theta_n\neq0$. Moreover $\theta_n(x_n+y_n\sqrt2)=-1$ and $y_n\sqrt2>x_n$ (as $2y_n^2=x_n^2+1$), so that
		\[
		|\theta_n|=\frac1{x_n+y_n\sqrt2}<\frac1{2x_n}<\frac1{4q_n}.
		\]
		Hence both differences have absolute value smaller than $q_n^{-1}\le q_n^{-1/2-\varepsilon}$ for $0<\varepsilon\le1/2$. Since $u=1$, we have $H(u)=1$ and $d(u)=1$, so the right-hand side of~\eqref{eq:main} equals $q_n^{-1/2-\varepsilon}$, and~\eqref{eq:main} holds. Finally, $|\alpha_1q_nu|=\sqrt2\,q_n>1$. The numbers $\alpha_1,\alpha_2$ are linearly independent over $\Q$ and $\beta_1,\beta_2$ are irrational, so the hypotheses of Statement~\ref{prblm} are satisfied, while the pairwise distinct tuples $(1,q_n,y_n,y_n+q_n)$ satisfy~\eqref{eq:main}.

		(ii) Put $u_n:=2^{-n}\in\Gamma$ and $\delta_n:=q_n2^{-n}+\sqrt5$. As $q_n$ is the integer nearest to $-\sqrt5\cdot2^n$ and $\sqrt5\notin\Q$, we have
		\[
		0<|\delta_n|=2^{-n}\,\bigl|q_n+\sqrt5\cdot2^n\bigr|\le2^{-n-1}.
		\]
		Since $\beta_j=\sqrt5\,\alpha_j$, we get $\alpha_jq_nu_n+\beta_j=\alpha_j\delta_n$, and hence
		\[
		0<|\alpha_jq_nu_n+\beta_j-0|\le\sqrt{\ell_j}\;2^{-n-1}\qquad(1\le j\le r).
		\]
		On the other hand, $H(u_n)=2^n$, $d(u_n)=1$ and $|q_n|\le\sqrt5\cdot2^n+\frac12<3\cdot2^n$. As $1/r+\varepsilon<1$, the right-hand side of~\eqref{eq:main} is therefore larger than
		\[
		2^{-n\varepsilon}\,(3\cdot2^n)^{-1/r-\varepsilon}=3^{-1/r-\varepsilon}\,2^{-n(1/r+2\varepsilon)}>\tfrac13\,2^{-n(1/r+2\varepsilon)}.
		\]
		Since $1/r+2\varepsilon<1$, we have $\frac13\,2^{-n(1/r+2\varepsilon)}\ge\sqrt{\ell_j}\,2^{-n-1}$ for all $j$ as soon as $2^{n(1-1/r-2\varepsilon)}\ge\frac32\max_j\sqrt{\ell_j}$, and for these $n$ the tuple $(u_n,q_n,0,\dots,0)$ satisfies~\eqref{eq:main}. Moreover, $|\alpha_iq_nu_n|=\sqrt{\ell_i}\,|q_n2^{-n}|\ge\sqrt2\,(\sqrt5-\tfrac14)>1$ for all $i$ and all $n\ge1$.

		By a Theorem of Besicovitch~\cite{Be}, the square roots of distinct squarefree positive integers are linearly independent over $\Q$. The integers $1,\ell_1,\dots,\ell_r$ are distinct and squarefree, and so are $1,5\ell_1,\dots,5\ell_r$, because $\ell_j\neq5$. Hence $1,\alpha_1,\dots,\alpha_r$ are linearly independent over $\Q$, and so are $1,\beta_1,\dots,\beta_r$. In particular, the hypotheses of Statement~\ref{prblm} are satisfied, while~\eqref{eq:main} has infinitely many solutions.
	\end{proof}

	\subsection{The space \texorpdfstring{$E$}{E} and Galois twists}\label{ss:E}
	Let $E:=\Q\times\Q^r\times F$; this is a $\Q$-vector space of dimension $N:=1+r+d$, whose elements we write as $y=(x_0,x_1,\dots,x_r,z)$. On $K^N$ we use the coordinates $X_0,X_1,\dots,X_r,Z_1,\dots,Z_d$, and we define the $\Q$-linear map $\iota\colon E\to K^N$ by
	\[
	\iota(y):=(x_0,x_1,\dots,x_r,\sigma_1(z),\dots,\sigma_d(z)).
	\]
	For a $\Q$-subspace $V\subset E$ we denote by $V_K$ the $K$-linear span of $\iota(V)$.

	Let $\omega_1,\dots,\omega_d$ be a $\Q$-basis of $F$. The matrix $(\sigma_i(\omega_h))_{i,h}$ is invertible, since the square of its determinant is the discriminant of this basis. Hence $\iota$ maps the $\Q$-basis of $E$ consisting of the unit vectors of $\Q\times\Q^r$ and the elements $(0,\mathbf0,\omega_h)$ to a $K$-basis of $K^N$. Since any two $\Q$-bases of $E$ differ by an invertible rational matrix and $\iota$ is $\Q$-linear, $\iota$ maps every $\Q$-basis of $E$ to a $K$-basis of $K^N$; in particular, $\iota$ is injective. Now let $V\subset E$ be a subspace, and extend a $\Q$-basis $b_1,\dots,b_m$ of $V$ to a $\Q$-basis $b_1,\dots,b_N$ of $E$. Then $\iota(b_1),\dots,\iota(b_N)$ is a $K$-basis of $K^N$, and $V_K$ is spanned by $\iota(b_1),\dots,\iota(b_m)$. If $y=\sum_kc_kb_k$ with $c_k\in\Q$, then $\iota(y)=\sum_kc_k\iota(b_k)$, and this lies in $V_K$ if and only if $c_k=0$ for $k>m$. Therefore
	\begin{equation}\label{eq:iota}
		\dim_KV_K=\dim_\Q V,\qquad\text{and}\qquad y\in V\iff\iota(y)\in V_K\quad(y\in E).
	\end{equation}

	The trace form $(z,z')\mapsto\Tr_{F/\Q}(zz')$ of $F/\Q$ is non-degenerate. Hence every $\Q$-linear form $\varphi\colon E\to\Q$ can be written uniquely as
	\[
	\varphi(y)=gx_0+\sum_{j=1}^r\gamma_jx_j-\Tr_{F/\Q}(tz)\qquad\text{with }(g,\bga,t)\in\Q\times\Q^r\times F.
	\]
	We then write $\varphi=\varphi_{(g,\bga,t)}$ and put
	\[
	\hphi:=gX_0+\sum_{j=1}^r\gamma_jX_j-\sum_{i=1}^d\sigma_i(t)Z_i.
	\]
	Since $\Tr_{F/\Q}(tz)=\sum_i\sigma_i(t)\sigma_i(z)$, we have $\hphi(\iota(y))=\varphi(y)$ for $y\in E$. For a subspace $V\subset E$ we denote by $V^\perp$ the space of $\Q$-linear forms on $E$ which vanish on $V$. If $\varphi_1,\dots,\varphi_\rho$ is a $\Q$-basis of $V^\perp$, then
	\begin{equation}\label{eq:annihilator}
		\hphi_1,\dots,\hphi_\rho\text{ is a $K$-basis of the space of linear forms on $K^N$ which vanish on $V_K$.}
	\end{equation}
	Indeed, the $\hphi_a$ vanish on $\iota(V)$ and hence on $V_K$. Suppose that $\sum_ac_a\hphi_a=0$ with $c_a\in K$, and write $c_a=\sum_hc_{a,h}\omega'_h$ with $c_{a,h}\in\Q$, where $(\omega'_h)$ is a $\Q$-basis of $K$. Evaluating at the points $\iota(y)$, $y\in E$, we get $\sum_h\bigl(\sum_ac_{a,h}\varphi_a(y)\bigr)\omega'_h=0$ with rational coefficients, so $\sum_ac_{a,h}\varphi_a=0$ for every $h$, and hence all $c_{a,h}=0$. Thus the $\hphi_a$ are linearly independent, and they form a basis because the space in question has dimension $N-\dim_KV_K=N-\dim_\Q V=\rho$ by~\eqref{eq:iota}.

	Let $\tau\in G$. Since $\tau\circ\sigma_i$ is an embedding of $F$ into $K$, there is a permutation $i\mapsto i^\tau$ of $\{1,\dots,d\}$ with $\tau\circ\sigma_i=\sigma_{i^\tau}$. For a linear form $f=A_0X_0+\sum_jA_jX_j+\sum_iB_iZ_i$ on $K^N$ with coefficients in $K$ we define the \emph{twist}
	\[
	f^\tau:=\tau(A_0)X_0+\sum_{j=1}^r\tau(A_j)X_j+\sum_{i=1}^d\tau(B_i)Z_{i^\tau}.
	\]
	Since the $x_j$ are rational and $\tau(\sigma_i(z))=\sigma_{i^\tau}(z)$, we have
	\begin{equation}\label{eq:twist}
		f^\tau(\iota(y))=\tau\bigl(f(\iota(y))\bigr)\qquad(y\in E).
	\end{equation}
	Consequently, if the restrictions of $f_1,\dots,f_m$ to $V_K$ are linearly independent, then so are the restrictions of $f_1^\tau,\dots,f_m^\tau$. Indeed, if $\sum_kc_kf_k^\tau$ vanishes on $V_K$, then by~\eqref{eq:twist} we have $\sum_k\tau^{-1}(c_k)f_k(\iota(y))=0$ for all $y\in V$, so $\sum_k\tau^{-1}(c_k)f_k$ vanishes on $V_K$, and all $c_k$ vanish. Moreover, by~\eqref{eq:twist} and~\eqref{eq:psiv},
	\begin{equation}\label{eq:twistprod}
		\prod_{v\in\Minf}|f^{\psi_v}(\iota(y))|_v=\prod_{v\in\Minf}|\psi_v(f(\iota(y)))|_v=|f(\iota(y))|\qquad(y\in E).
	\end{equation}

	\subsection{The points and the basic linear forms}\label{ss:points}
	For $s=(w,q,\bp)\in\cA$ we put
	\[
	\Ys:=(1,\bp,qw)\in E,\qquad\Xs:=\iota(\Ys)=(1,\bp,q\sigma_1(w),\dots,q\sigma_d(w))\in K^N,
	\]
	and we let $\Lambda_j:=X_j-\lambda_jZ_1-\beta_jX_0$ $(1\le j\le r)$. The forms $X_0,Z_1,\dots,Z_d,\Lambda_1,\dots,\Lambda_r$ form a basis of the dual space of $K^N$, and
	\begin{equation}\label{eq:values}
		X_0(\Xs)=1,\qquad Z_i(\Xs)=q\sigma_i(w),\qquad\Lambda_j(\Xs)=-\eta_j(s).
	\end{equation}
	Substituting $X_j=\Lambda_j+\lambda_jZ_1+\beta_jX_0$ and using $\sigma_1(t)=t$, we get for $\varphi=\varphi_{(g,\bga,t)}$
	\begin{equation}\label{eq:hphiLambda}
		\hphi=\sum_{j=1}^r\gamma_j\Lambda_j+(g+\bga\cdot\bbe)X_0+(\bga\cdot\bla-t)Z_1-\sum_{i=2}^d\sigma_i(t)Z_i.
	\end{equation}

	\begin{lemma}\label{lem:heights}
		Let $s=(w,q,\bp)\in\cA$, and put $C_0:=1+\max_j(|\lambda_j|+|\beta_j|+C)$.
		\begin{enumerate}[label=\textup{(\alph*)}]
			\item $\|\Xs\|_v=1$ for $v\notin S$, and $H(\Xs)=\prod_{v\in S}\|\Xs\|_v\le C_0\,\cH(s)^{2[K:\Q]}$.
			\item For every $c\ge1$ only finitely many $s\in\cA$ satisfy $\cH(s)\le c$.
			\item $|\eta_j(s)|<C\,\cH(s)^{-\varepsilon}$ for $1\le j\le r$, and every $Y\in E$ equals $\Ys$ for only finitely many $s\in\cA$.
		\end{enumerate}
	\end{lemma}

	\begin{proof}
		(a) Let $v\notin S$. The coordinates of $\Xs$ are $S$-integral and first one is 1 hence  $\|\Xs\|_v=1$, and $H(\Xs)=\prod_{v\in S}\|\Xs\|_v$.

		By~\eqref{eq:conjbound} and $d(w)\le[K:\Q]$, we have $|\tau(\sigma_i(w))|\le H(w)^{[K:\Q]}$ for all $\tau\in G$ and all $i$. Since $p_j=\lambda_jqw+\beta_j-\eta_j(s)$ and $|\eta_j(s)|<C$ by~\eqref{eq:setting}, we get
		\[
		|p_j|\le|\lambda_j||q|H(w)^{[K:\Q]}+|\beta_j|+C\le C_0\,|q|H(w)^{[K:\Q]}.
		\]
       Hence
    \begin{eqnarray*}
		H(\Xs)&=&\prod_{v\in M_\infty}\|\Xs\|_v \cdot \prod_{v\in S\setminus M_\infty}\|\Xs\|_v\\
        &\le & \prod_{v\in M_\infty}\left(C_0|q|H(w)^{[K:\Q]}\right)^{\frac{n_v}{[K:\Q]}} \cdot \prod_{i=1}^{d}H(\sigma_i(w))\\
        &\leq& C_0\cH(s)^{2[K:\Q]}
	\end{eqnarray*}
		(b) If $\cH(s)\le c$, then $H(w)\le c$ and $|q|\le c$. By Northcott's Theorem, $w$ and $q$ take only finitely many values, and so do the integers $p_j$, since $|p_j|\le C_0|q|H(w)^{[K:\Q]}$.

		(c) Since $H(w)\ge1$ and $|q|\ge1$, \eqref{eq:setting} gives $|\eta_j(s)|<CH(w)^{-\varepsilon}|q|^{-\varepsilon}=C\cH(s)^{-\varepsilon}$. Now fix $Y=(1,\bp,z)\in E$, and let $s=(w,q,\bp)\in\cA$ with $\Ys=Y$. Then $qw=z$, so $\eta_1(s)=\lambda_1z+\beta_1-p_1$ is a non-zero number which depends only on $Y$. By the first assertion, $\cH(s)<(C/|\eta_1(s)|)^{1/\varepsilon}$, and by~(b) there are only finitely many such $s$.
	\end{proof}

	\begin{proposition}\label{prop:dichotomy}
		Suppose that $\cA$ is infinite. Then there is an infinite subset $\Sigma\subset\cA$ for which one of the following holds.
		\begin{enumerate}[label=\textup{(\Roman*)}]
			\item $d\ge2$, and there are $i\neq i'$ such that $\sigma_i(w)/\sigma_{i'}(w)$ is the same for all $(w,q,\bp)\in\Sigma$.
			\item There are, an integer $1\le\rho\le r$, linearly independent vectors $\bga^{(1)},\dots,\bga^{(\rho)}\in\Q^r$, numbers $g_1,\dots,g_\rho\in\Q$ and $t_1,\dots,t_\rho\in F$, and a set $\cZ\subset\{1,\dots,d\}$ such that:
			\begin{enumerate}[label=\textup{(II.\arabic*)},leftmargin=3.2em]
				\item $\bga^{(a)}\cdot\bp+g_a=q\Tr_{F/\Q}(t_aw)$ for all $(w,q,\bp)\in\Sigma$ and $1\le a\le\rho$;
				\item $q\sigma_i(w)$ tends to $0$ along $\Sigma$ for every $i\in\cZ$;
				\item the space $\Xi:=\{\bxi\in K^\rho:\mu_i(\bxi)=0\text{ for all }i\notin\cZ\}$ is non-zero, where
				\[
				\mu_1(\bxi):=\sum_{a=1}^\rho\xi_a\bigl(\bga^{(a)}\cdot\bla-t_a\bigr),\qquad\mu_i(\bxi):=-\sum_{a=1}^\rho\xi_a\sigma_i(t_a)\quad(2\le i\le d).
				\]
			\end{enumerate}
		\end{enumerate}
	\end{proposition}
    
	\begin{lemma}\label{lem:Phi}
		In case~\textup{(II)} put $\Phi(\bxi):=\sum_a\xi_a\bigl(g_a+\bga^{(a)}\cdot\bbe\bigr)$ and $\bc(\bxi):=\sum_a\xi_a\bga^{(a)}$ for $\bxi\in K^\rho$. Then
		\begin{equation}\label{eq:Phi}
			\Phi(\bxi)+\sum_{i=1}^d\mu_i(\bxi)\,q\sigma_i(w)=\bc(\bxi)\cdot\bet(s)\qquad(s=(w,q,\bp)\in\Sigma,\ \bxi\in K^\rho),
		\end{equation}
		and $\Phi$ vanishes on $\Xi$.
	\end{lemma}

	\begin{proof}
		Let $s=(w,q,\bp)\in\Sigma$ and $1\le a\le\rho$. Substituting $p_j=\lambda_jqw+\beta_j-\eta_j(s)$ into~(II.1) and using $\Tr_{F/\Q}(t_aw)=\sum_{i=1}^d\sigma_i(t_a)\sigma_i(w)$, $\sigma_1(t_a)=t_a$ and $\sigma_1(w)=w$, we get
		\[
		g_a+\bga^{(a)}\cdot\bbe+\bigl(\bga^{(a)}\cdot\bla-t_a\bigr)\,qw-\sum_{i=2}^d\sigma_i(t_a)\,q\sigma_i(w)=\bga^{(a)}\cdot\bet(s),
		\]
		which is~\eqref{eq:Phi} for the $a$-th unit vector $\bxi=\be_a$. Both sides of~\eqref{eq:Phi} are linear in $\bxi$, so~\eqref{eq:Phi} holds for all $\bxi\in K^\rho$. Now let $\bxi\in\Xi$. Then $\mu_i(\bxi)=0$ for $i\notin\cZ$, and~\eqref{eq:Phi} gives
		\[
		\Phi(\bxi)=\bc(\bxi)\cdot\bet(s)-\sum_{i\in\cZ}\mu_i(\bxi)\,q\sigma_i(w)\qquad(s\in\Sigma).
		\]
		By Lemma~\ref{lem:heights}\,(b), $\cH(s)$ tends to infinity along $\Sigma$, so $\bet(s)\to0$ by Lemma~\ref{lem:heights}\,(c), and $q\sigma_i(w)\to0$ for $i\in\cZ$ by~(II.2). Hence $\Phi(\bxi)=0$.
	\end{proof}

	We now prepare the proof of Proposition~\ref{prop:dichotomy}. By Lemma~\ref{lem:heights}\,(c), the map $s\mapsto\Ys$ has finite fibres on $\cA$. If $\cA$ is infinite, we may therefore fix an infinite subset $\cA_0\subset\cA$ on which $s\mapsto\Ys$ is injective. For a $\Q$-subspace $V\subset E$ we put $m:=\dim V$, $\rho:=N-m$,
	\[
	\cA_V:=\{s\in\cA_0:\Ys\in V\}\qquad\text{and}\qquad V_0^\perp:=\{\varphi_{(g,\bga,t)}\in V^\perp:\bga=\mathbf0\}.
	\]

	Suppose that $V_0^\perp=0$. Then the map $\varphi_{(g,\bga,t)}\mapsto\bga$ is injective on $V^\perp$, so that $\rho=\dim V^\perp\le r$. We choose a basis $\bga^{(1)},\dots,\bga^{(\rho)}$ of its image in reduced row echelon form, with pivot positions $\pi(1)<\dots<\pi(\rho)$; thus $\gamma^{(a)}_{\pi(b)}=1$ if $a=b$, and $\gamma^{(a)}_{\pi(b)}=0$ otherwise. Let $\varphi_a=\varphi_{(g_a,\bga^{(a)},t_a)}$ $(1\le a\le\rho)$ be the corresponding basis of $V^\perp$, and let $\Jfree$ be the complement of $\{\pi(1),\dots,\pi(\rho)\}$ in $\{1,\dots,r\}$. Then each $\hphi_a$ is the sum of $X_{\pi(a)}$ and a linear combination of $X_0$, the $X_j$ with $j\in\Jfree$, and $Z_1,\dots,Z_d$. Let
	\[  \cM:=\{X_0\}\cup\{X_j:j\in\Jfree\}\cup\{Z_1,\dots,Z_d\},
	\]
	a set of $1+(r-\rho)+d=m$ forms. 
    Replacing $X_{\pi(a)}$ by $\hphi_a$ $(1\le a\le\rho)$ in the coordinate basis of the dual space of $K^N$ is a unitriangular change of basis, so $\cM\cup\{\hphi_1,\dots,\hphi_\rho\}$ is a basis of this dual space. As the $\hphi_a$ vanish on $V_K$, the restrictions of the forms in $\cM$ span the dual space of $V_K$, which has dimension $m$ by~\eqref{eq:iota}. Hence
	\begin{equation}\label{eq:nonarch}
		\text{the restrictions to $V_K$ of the $m$ forms in $\cM$ form a basis of the dual space of $V_K$.}
	\end{equation}
	We define $\mu_1,\dots,\mu_d$, $\Phi$ and $\bc$ by the formulas of Proposition~\ref{prop:dichotomy} and Lemma~\ref{lem:Phi} for these $\bga^{(a)}$, $g_a$ and $t_a$. Then~\eqref{eq:hphiLambda} gives
	\begin{equation}\label{eq:combination}
		\sum_{a=1}^\rho\xi_a\hphi_a=\sum_{j=1}^rc_j(\bxi)\Lambda_j+\Phi(\bxi)X_0+\sum_{i=1}^d\mu_i(\bxi)Z_i\qquad(\bxi\in K^\rho).
	\end{equation}
	Finally, we put $\varepsilon_1:=r\varepsilon/2$, and for $s=(w,q,\bp)\in\cA$ we let $\cZ(s)$ be the set of $i\in\{1,\dots,d\}$ with $|q\sigma_i(w)|<\cH(s)^{-\varepsilon_1/\rho}$ if $\rho\ge1$, and $\cZ(s):=\emptyset$ if $\rho=0$.

	\begin{lemma}\label{lem:key}
		Let $V\subset E$ be a subspace with $V_0^\perp=0$ and $m\ge2$, and let $\Sigma\subset\cA_V$ be an infinite set on which $\cZ(s)=\cZ$ is constant. If the restrictions to $V_K$ of the forms in
		\[
		\cL:=\{\Lambda_1,\dots,\Lambda_r\}\cup\{Z_i:i\in\cZ\}
		\]
		are linearly independent, then the points $\Ys$, $s\in\Sigma$, lie in finitely many proper subspaces of $V$.
	\end{lemma}

	\begin{proof}
		Put $\cB:=\{X_0\}\cup\{Z_i:i\notin\cZ\}$. The forms in $\cL\cup\cB$ are $X_0$, $Z_1,\dots,Z_d$ and $\Lambda_1,\dots,\Lambda_r$, so they form a basis of the dual space of $K^N$, and their restrictions span the dual space of $V_K$. Since the restrictions of the forms in $\cL$ are linearly independent, we can complete them by restrictions of forms in $\cB$ to a basis: there is $\cB'\subset\cB$ such that the restrictions of the forms in $\cF:=\cL\cup\cB'$ form a basis of the dual space of $V_K$. Then $|\cF|=m$, and as $|\cL|+|\cB|=N$, we get $|\cB\setminus\cB'|=N-m=\rho$.

		Let $I:=\{i:Z_i\in\cF\}$. If $i\notin I$, then $Z_i\notin\cL$, so that $i\notin\cZ$, and $Z_i\in\cB\setminus\cB'$. Hence there are at most $\rho$ indices $i\notin I$, and $|q\sigma_i(w)|\ge\cH(s)^{-\varepsilon_1/\rho}$ for each of them, by the definition of $\cZ(s)=\cZ$. Since $\cH(s)\ge1$, we obtain
		\begin{equation}\label{eq:notI}
			\prod_{i\notin I}|q\sigma_i(w)|\ge\cH(s)^{-\varepsilon_1}\qquad(s=(w,q,\bp)\in\Sigma);
		\end{equation}
		if $\rho=0$, the product is empty.

		For $v\in\Minf$ let $\cF_v:=\{f^{\psi_v}:f\in\cF\}$, and for $v\in S\setminus\Minf$ let $\cF_v:=\cM$. By the remark following~\eqref{eq:twist} and by~\eqref{eq:nonarch}, for every $v\in S$ the restrictions to $V_K$ of the $m$ forms in $\cF_v$ are linearly independent. For $s\in\Sigma$ put
		\[
		\Pi(s):=\prod_{v\in S}\prod_{f\in\cF_v}|f(\Xs)|_v.
		\]
		By~\eqref{eq:twistprod} and~\eqref{eq:values}, the archimedean places contribute
		\[
		\prod_{v\in\Minf}\prod_{f\in\cF}|f^{\psi_v}(\Xs)|_v=\prod_{f\in\cF}|f(\Xs)|=\prod_{j=1}^r|\eta_j(s)|\prod_{i\in I}|q\sigma_i(w)|,
		\]
		because $\Lambda_j(\Xs)=-\eta_j(s)$, $Z_i(\Xs)=q\sigma_i(w)$ and $X_0(\Xs)=1$. Also $X_j(\Xs)=p_j$ we have for $v\in S\setminus\Minf$ 
		\[
		\prod_{f\in\cM}|f(\Xs)|_v=\prod_{j\in\Jfree}|p_j|_v\prod_{i=1}^d|q\sigma_i(w)|_v\le\prod_{i=1}^d|q\sigma_i(w)|_v,
		\]
		as the $p_j$ are rational integers. Now $\Nm_{F/\Q}(w)=\prod_i\sigma_i(w)$ is a rational number and an $S$-unit. By the product formula and since $|x|=\prod_{v\in\Minf}|x|_v$ for $x\in\Q$, we get
		\[
		\prod_{v\in S\setminus\Minf}\prod_{i=1}^d|q\sigma_i(w)|_v=\prod_{v\in S\setminus\Minf}|q|_v^d\cdot\prod_{v\in S\setminus\Minf}|\Nm_{F/\Q}(w)|_v=\prod_{v\in S\setminus\Minf}|q|_v^d\cdot|\Nm_{F/\Q}(w)|^{-1}.
		\]
		On the other hand, $\prod_{i\in I}|q\sigma_i(w)|=|q|^d\,|\Nm_{F/\Q}(w)|\big/\prod_{i\notin I}|q\sigma_i(w)|$. Multiplying these two identities and using $|q|^d\prod_{v\in S\setminus\Minf}|q|_v^d=\prod_{v\in S}|q|_v^d\le|q|^d$ (as $|q|_v\le1$ for non-archimedean $v$) together with~\eqref{eq:notI}, we obtain
    \begin{eqnarray*}
	\prod_{i\in I}|q\sigma_i(w)|\prod_{v\in S\setminus\Minf}\prod_{i=1}^d|q\sigma_i(w)|_v&=&\frac{|q|^d|\Nm(w)|\prod_{v\in S\setminus M_\infty}|q|^d_v|\Nm(w)|^{-1}}{\prod_{i\notin I}|q\sigma_i(w)} \\
    &=& \frac{|q|^d\prod_{v\in S\setminus M_\infty}|q|_v^d}{\prod_{i\notin I}|q\sigma_i(w)|}\\
    &\le &|q|^d\,\cH(s)^{\varepsilon_1}.
   \end{eqnarray*}
		By~\eqref{eq:setting}, $d\le D$, $|q|\ge1$ and $\varepsilon_1=r\varepsilon/2$, we conclude that
		\[
		\Pi(s)\le\prod_{j=1}^r|\eta_j(s)|\cdot|q|^d\cH(s)^{\varepsilon_1}<C^rH(w)^{-r\varepsilon}|q|^{d-D-r\varepsilon}\cH(s)^{\varepsilon_1}\le C^r\cH(s)^{-r\varepsilon+\varepsilon_1}=C^r\cH(s)^{-\varepsilon_1}.
		\]
		By Lemma~\ref{lem:heights}\,(a) we have $\cH(s)\ge(H(\Xs)/C_0)^{1/(2[K:\Q])}$, hence \[\Pi(s)\le C_1H(\Xs)^{-2\varepsilon_2}\]
        where $\varepsilon_2:=r\varepsilon/(8[K:\Q])$ and $C_1:=C^rC_0^{2\varepsilon_2}$.

		The points $\Xs$, $s\in\Sigma$, are pairwise distinct, since $s\mapsto\Ys$ is injective on $\cA_0$ and $\iota$ is injective; as their first coordinate is $1$, they define pairwise distinct points of $\PP^{N-1}(K)$, and $H(\Xs)$ tends to infinity along $\Sigma$ by Northcott's Theorem. Hence $C_1H(\Xs)^{-2\varepsilon_2}\le H(\Xs)^{-\varepsilon_2}$ for all but finitely many $s\in\Sigma$, and for these $s$, by Lemma~\ref{lem:heights}\,(a),
		\[
		\prod_{v\in S}\prod_{f\in\cF_v}\frac{|f(\Xs)|_v}{\|\Xs\|_v}=\frac{\Pi(s)}{H(\Xs)^m}\le H(\Xs)^{-m-\varepsilon_2}.
		\]
		By the Subspace Theorem with $W=V_K$, these points $\Xs$ lie in finitely many proper subspaces $W_1,\dots,W_h$ of $V_K$. Let $V_\ell$ be the $\Q$-span of the $\Ys$ with $\Xs\in W_\ell$. Then $(V_\ell)_K\subset W_\ell$, so that $\dim V_\ell<m$ by~\eqref{eq:iota}, and $V_\ell\subset V$. The remaining finitely many $\Ys$ lie on finitely many lines, which are proper subspaces of $V$ as $m\ge2$.
	\end{proof}

	\begin{proof}[Proof of Proposition~\ref{prop:dichotomy}]
		The set $\cA_E=\cA_0$ is infinite. Among the subspaces $V\subset E$ for which $\cA_V$ is infinite, choose one of minimal dimension $m$. Then every proper subspace of $V$ contains $\Ys$ for only finitely many $s\in\cA_V$. Moreover $m\ge2$, since a line contains at most one point with first coordinate $1$ and $s\mapsto\Ys$ is injective on $\cA_0$.

		Suppose first that $V_0^\perp\neq0$, and let $\varphi_{(g,\mathbf0,t)}\in V_0^\perp$ be non-zero. For $s=(w,q,\bp)\in\cA_V$ we have $0=\varphi_{(g,\mathbf0,t)}(\Ys)=g-\Tr_{F/\Q}(tqw)$, that is,
		\[
		g=q\Tr_{F/\Q}(tw)=q\sum_{i=1}^d\sigma_i(t)\sigma_i(w)\qquad(s\in\cA_V).
		\]
		If $t=0$, then $g=0$ and $\varphi_{(g,\mathbf0,t)}=0$, which is not the case; hence $t\neq0$, and $\sigma_i(t)\neq0$ for all $i$. If $g=0$, then $\sum_i\sigma_i(t)\sigma_i(w)=0$ with $tw\neq0$, so that $d\ge2$, and Lemma~\ref{lem:sunit}\,(a), applied with $c_i=\sigma_i(t)$ and $y_i=\sigma_i(w)\in\OS$, gives~(I).

		Let $g\neq0$. Write $q=q_1q_2$, where $q_1$ is the largest positive divisor of $q$ composed of primes lying below $S$, so that $q_2$ is coprime to all these primes. Then $q_1$ is an $S$-unit, so $w_1:=q_1w\in\OS\cap F$, and $g=q_2\Tr_{F/\Q}(tw_1)$. Let $b\in\N$ be such that $bt$ is an algebraic integer. Then $btw_1$ and its conjugates are $S$-integral, because $S$ is $G$-stable, so the rational number $\Tr_{F/\Q}(btw_1)$ is $S$-integral hence its denominator is composed of primes lying below $S$. Write $bg=n_1/n_2$ in lowest terms, with $n_1\neq0$ we have
        \[\frac{n_1}{n_2}=q_2\Tr_{F/\Q}(btw_1).\]
        Since $q_2$ is coprime to the primes below $S$, it follows that $q_2$ divides $n_1$. Hence $q_2$ takes only finitely many values, and it is constant on an infinite subset of $\cA_V$. On this subset $\sum_i\sigma_i(t)\sigma_i(w_1)=g/q_2$ is a non-zero constant, so by Lemma~\ref{lem:sunit}\,(b) some $\sigma_i(w_1)$, and hence $w_1$ and $qw=q_2w_1$, is constant on an infinite subset. As $|p_j-\lambda_jqw-\beta_j|=|\eta_j(s)|<C$, the integers $p_j$ then take only finitely many values, so the point $\Ys=(1,\bp,qw)$ takes only finitely many values on an infinite subset of $\cA_0$. This contradicts the injectivity of $s\mapsto\Ys$ on $\cA_0$.

		Now let $V_0^\perp=0$. Since there are only finitely many subsets of $\{1,\dots,d\}$, we can choose an infinite set $\Sigma\subset\cA_V$ on which $\cZ(s)=\cZ$ is constant. The points $\Ys$, $s\in\Sigma$, do not lie in finitely many proper subspaces of $V$, since $V$ has minimum dimension with $\cA_V$ infinite. By Lemma~\ref{lem:key}, the restrictions to $V_K$ of the forms in $\cL$ are linearly dependent. In particular $\rho\ge1$, since for $\rho=0$ we have $V_K=K^N$ and $\cL$ is part of a basis of the dual space of $K^N$. Hence there exists $A_j,B_i\in K$ with $1\le j\le r$ and $i\in\cZ$ not all zero such that
        \[\sum_{j=1}^{r}A_j\Lambda_j+\sum_{i\in\cZ}B_iZ_i\] 
        vanishes on $V_K$. By~\eqref{eq:annihilator} there exists $\bxi\in K^\rho$, $\bxi\neq \mathbf 0$ such that
        \[\sum_{j=1}^{r}A_j\Lambda_j+\sum_{i\in\cZ}B_iZ_i=\sum_a\xi_a\hphi_a.\]
        Comparing with~\eqref{eq:combination}, and using that $X_0,Z_1,\dots,Z_d,\Lambda_1,\dots,\Lambda_r$ form a basis, we get $\Phi(\bxi)=0$ and $\mu_i(\bxi)=0$ for all $i\notin\cZ$. Hence $\bxi\in\Xi$, which proves~(II.3). Property~(II.1) is the equation $\varphi_a(\Ys)=0$, and~(II.2) holds because $|q\sigma_i(w)|<\cH(s)^{-\varepsilon_1/\rho}$ for $i\in\cZ$, while $\cH(s)$ tends to infinity along $\Sigma$ by Lemma~\ref{lem:heights}\,(b). Finally, $1\le\rho\le r$ and the vectors $\bga^{(a)}$ are linearly independent. Indeed, $\rho\ge1$ was shown above. Suppose that $\sum_ac_a\bga^{(a)}=\mathbf0$ with $c_1,\dots,c_\rho\in\Q$ not all zero. Since the representation $\varphi=\varphi_{(g,\bga,t)}$ is unique, it is linear in $(g,\bga,t)$, so
        
        \[\varphi:=\sum_{a=1}^\rho c_a\varphi_a=\varphi_{(g,\mathbf0,t)}\qquad\text{with }g:=\sum_ac_ag_a,\ t:=\sum_ac_at_a.\]
       As $\varphi_1,\dots,\varphi_\rho$ is a basis of $V^\perp$, the form $\varphi$ is a non-zero element of $V_0^\perp$ a contradiction to $V_0^\perp=0$. This proves~(II).
       \end{proof}

	\begin{proposition}\label{prop:descent}
		Let $L_0\subset K$ be a subfield which is Galois over $\Q$, and let $\bbe\in K^r$. Assume that either $r=1$ and $\beta_1\notin\Q$, or there is a field $M$ with $L_0\subset M\subset K$ over which $1,\beta_1,\dots,\beta_r$ are linearly independent. Then $\cA(F,\bla,\bbe,C,\varepsilon,D)$ is finite for every subfield $F\subset L_0$, every $\bla\in K^r$ \textup{(}in the second case, every $\bla\in M^r$\textup{)}, all $C,\varepsilon>0$ and every $D\ge[F:\Q]$.
	\end{proposition}

	\begin{proof}
		We use induction on $[F:\Q]$. Let $F\subset L_0$, $\bla$, $C$, $\varepsilon$ and $D\ge[F:\Q]$ be as in the statement, assume that the assertion holds for all subfields of $L_0$ of smaller degree, and suppose that $\cA:=\cA(F,\bla,\bbe,C,\varepsilon,D)$ is infinite. Let $\Sigma\subset\cA$ be an infinite set as in Proposition~\ref{prop:dichotomy}.

		We first show that alternative~(II) cannot occur. Suppose that it does, with $\rho$, $\bga^{(a)}$, $g_a$, $t_a$ and $\cZ$ as there. In the first case of the proposition we have $r=1$, hence $\rho=1$, and $\Xi$ is a non-zero subspace of $K$, so $\Xi=K$. Lemma~\ref{lem:Phi} gives $0=\Phi(1)=g_1+\gamma^{(1)}_1\beta_1$ with $g_1\in\Q$ and $\gamma^{(1)}_1\in\Q\setminus\{0\}$; hence $\beta_1\in\Q$, a contradiction. In the second case, the linear forms $\mu_i$ which define $\Xi$ have coefficients in $M$. Indeed, $\bga^{(a)}\cdot\bla\in M$, as $\bga^{(a)}\in\Q^r$ and $\bla\in M^r$; moreover $t_a\in F\subset L_0\subset M$, and $\sigma_i(t_a)\in L_0\subset M$ for every $i$, because $L_0$ is normal over $\Q$. Since $\Xi$ is the space of solutions in $K^\rho$ of a system of linear equations with coefficients in $M$, and $\Xi\neq0$, the system has a non-zero solution $\bxi\in M^\rho$. By Lemma~\ref{lem:Phi},
		\[
		0=\Phi(\bxi)=\sum_{a=1}^\rho\xi_ag_a+\bc(\bxi)\cdot\bbe.
		\]
		This is a linear relation among $1,\beta_1,\dots,\beta_r$ with coefficients $\sum_a\xi_ag_a$ and $c_j(\bxi)$ in $M$. It is non-trivial, because $\bc(\bxi)=\sum_a\xi_a\bga^{(a)}\neq0$: the vectors $\bga^{(a)}$ have rational coordinates and are linearly independent over $\Q$, hence also over $M$. This contradicts the assumption on $\bbe$.

		Hence alternative~(I) holds: $d\ge2$, and there are $i\neq i'$ such that $\sigma_i(w)/\sigma_{i'}(w)$ is the same for all $(w,q,\bp)\in\Sigma$. Let $F':=\{x\in F:\sigma_i(x)=\sigma_{i'}(x)\}$. This is a subfield of $F$, and $F'\neq F$ since $\sigma_i\neq\sigma_{i'}$. Fix $(w_0,q_0,\bp_0)\in\Sigma$, and for $s=(w,q,\bp)\in\Sigma$ put $w':=w/w_0$. Then $w'\in\OS\cap F$ and $\sigma_i(w')=\sigma_{i'}(w')$, so $w'\in F'$. Moreover $H(w')\le H(w)H(w_0)$, that is, $H(w)^{-\varepsilon}\le H(w_0)^{\varepsilon}H(w')^{-\varepsilon}$, and
		\[
		\eta_j(s)=(w_0\lambda_j)\,q\,w'+\beta_j-p_j\qquad(1\le j\le r).
		\]
		Therefore $(w',q,\bp)$ belongs to $\cA(F',w_0\bla,\bbe,CH(w_0)^\varepsilon,\varepsilon,D)$. Here $D\ge[F:\Q]>[F':\Q]$, and in the second case $w_0\bla\in M^r$, because $w_0\in F\subset M$. By the induction hypothesis this set is finite. Since $s\mapsto(w',q,\bp)$ is injective on $\Sigma$, this contradicts the infinitude of $\Sigma$. (If $[F:\Q]=1$, then $d=1$ and~(I) cannot hold, so that $\cA$ is finite without appeal to the induction hypothesis.)
	\end{proof}

	\begin{proof}[Proof of Theorem~\ref{thm:A}]
		Let $K\subset\C$ be the Galois closure of $L(\alpha_1,\dots,\alpha_r,\beta_1,\dots,\beta_r)$ over $\Q$. Fix a finite set of generators of $\Gamma$, and let $S$ consist of the archimedean places of $K$ and of all places $v$ such that $|\gamma|_v\neq1$ for some generator $\gamma$, together with all their $G$-conjugates. Then $S$ is finite and $G$-stable, and $\Gamma\subset\OS\cap L$. Let $(u,q,\bp)\in\Gamma\times(\Z\setminus\{0\})\times\Z^r$ satisfy~\eqref{eq:main}, and put $F:=\Q(u)$, so that $F\subset L$ and $[F:\Q]=d(u)$. Then $(u,q,\bp)\in\cA(F,\bal,\bbe,1,\varepsilon,[F:\Q])$. Since $L$ has only finitely many subfields, it suffices to show that each of these sets is finite. In case~(a) this follows from Proposition~\ref{prop:descent} with $\bla:=\bal\in K^r$, and in case~(b) from Proposition~\ref{prop:descent} with $M:=L_{\bal}$ and $\bla:=\bal\in M^r$.
	\end{proof}

  \begin{proof}[Proof of Theorem~\ref{thm:B}]
	Let $K\subset\C$ be the Galois closure of $\Q(\alpha_1,\dots,\alpha_r,\beta_1,\dots,\beta_r)$ over $\Q$, and let $S$ consist of the archimedean places of $K$ and the places above the primes dividing the numerators or denominators of a fixed finite set of generators of $\Gamma$. Then $S$ is $G$-stable and $\Gamma\subset\OS$. As $d(u)=1$ for $u\in\Gamma$, every solution of~\eqref{eq:mainQ} lies in $\cA:=\cA(\Q,\bal,\bbe,1,\varepsilon,1)$, where $F=\Q$ and $d=1$.

	Suppose that $\cA$ is infinite. As $d=1$, Proposition~\ref{prop:dichotomy} gives alternative~(II) on an infinite set $\Sigma\subset\cA$, with $\cZ\subset\{1\}$ and $t_a\in\Q$. Here~\eqref{eq:Phi} reads
	\begin{equation}\label{eq:Phi1}
		\Phi(\bxi)+\mu_1(\bxi)\,qw=\bc(\bxi)\cdot\bet(s)\qquad(s\in\Sigma),\qquad\mu_1(\bxi)=\sum_{a=1}^\rho\xi_a\bigl(\bga^{(a)}\cdot\bal-t_a\bigr).
	\end{equation}
	If $\cZ=\{1\}$, then $qw\to0$ along $\Sigma$ by~(II.2). As $\bet(s)\to0$, we get $p_j=\alpha_jqw+\beta_j-\eta_j(s)\to\beta_j$, hence $\beta_j\in\Z$ for all $j$. This contradicts~(B2); for $r\ge2$ take $x_0=0$. Hence $\cZ=\emptyset$, and $\Xi=\ker\mu_1$.

	If $\mu_1=0$, then $\bga^{(1)}\cdot\bal=t_1\in\Q$ is a non-trivial rational linear relation among $1,\alpha_1,\dots,\alpha_r$. Moreover $\Xi=K^\rho$ contains the first unit vector $\be_1$, and Lemma~\ref{lem:Phi} gives the non-trivial rational linear relation $0=\Phi(\be_1)=g_1+\bga^{(1)}\cdot\bbe$ among $1,\beta_1,\dots,\beta_r$. This contradicts~(B1). Hence $\mu_1\neq0$. As $\Xi=\ker\mu_1$ is non-zero by~(II.3), we have $\rho\ge2$, and therefore $r\ge2$. Since $\Phi$ vanishes on $\ker\mu_1$ by Lemma~\ref{lem:Phi}, there is $x_0\in K$ with $\Phi=-x_0\mu_1$. Choose $\bxi_0\in K^\rho$ such that $\mu_1(\bxi_0)\neq0$. Then~\eqref{eq:Phi1}  gives
	\[
	\mu_1(\bxi_0)\,(qw-x_0)=\bc(\bxi_0)\cdot\bet(s)\to0,
	\]
	so $qw\to x_0$ along $\Sigma$. As $qw$ is rational, $x_0$ is real, and $p_j=\alpha_jqw+\beta_j-\eta_j(s)\to\alpha_jx_0+\beta_j$, so that $\alpha_jx_0+\beta_j\in\Z$ for all $j$. This contradicts~(B2). Hence $\cA$ is finite.

	Finally, let $\Gamma\subset\{\pm1\}$. Then $qw\in\Z\setminus\{0\}$, so $qw\not\to0$, and the case $\cZ=\{1\}$ cannot occur. In the last case, $qw$ is an integer tending to $x_0$, so it is constant on an infinite subset of $\Sigma$; as $|p_j-\alpha_jqw-\beta_j|<1$, the point $\Ys=(1,\bp,qw)$ then takes only finitely many values on an infinite set, contrary to Lemma~\ref{lem:heights}\,(c). Thus~(B2) was not used in this case. \qed
 \end{proof}
 
 \begin{proof}[Proof of Theorem~\ref{thm:transc}]
 	Let $\Gamma:=\langle\vartheta\rangle=\{\vartheta^n:n\in\Z\}$. Then $\Q(\Gamma)=\Q(\vartheta)$, so $L$ is the field associated with $\Gamma$ in Theorem~\ref{thm:A}. As $\vartheta$ is not a root of unity, the map $n\mapsto\vartheta^n$ is injective, so the given tuples yield infinitely many distinct tuples $(\vartheta^n,q,\bp)\in\Gamma\times(\Z\setminus\{0\})\times\Z^r$. Since $d(\vartheta^n)\le\Delta$ and $|q|\ge1$, they satisfy~\eqref{eq:main}. Now suppose that $\alpha_1,\dots,\alpha_r$ are algebraic. If $r=1$ and $\beta_1\notin\Q$, then condition~(a) of Theorem~\ref{thm:A} holds; and if $1,\beta_1,\dots,\beta_r$ were linearly independent over $L(\alpha_1,\dots,\alpha_r)=L_{\bal}$, then condition~(b) would hold. In both cases Theorem~\ref{thm:A} gives a contradiction. This proves~(i) and~(ii).
 \end{proof}
	
\section{Proofs of theorems \ref{thm:C} to  \ref{thm:F}}\label{sec:proofsCE}

	Throughout this section $\Gamma\subset\Qbar^\times$ is a finitely generated group and $\delta\in\Qbar^\times$. We put $D_\Gamma:=[\Q(\Gamma):\Q]$, so that $d(u)\le D_\Gamma$ and, by~\eqref{eq:conjbound}, $|u|\le H(u)^{D_\Gamma}$ for $u\in\Gamma$.
    \begin{lemma}\label{lem:bounded}
	Let $\Gamma\subset\Qbar^\times$ be a finitely generated group, let $\delta\in\Qbar^\times$, $\beta\in\Qbar$, $\varepsilon>0$ and $B>0$. Then there are only finitely many $(u,q,p)\in\Gamma\times(\Z\setminus\{0\})\times\Z$ with $|qu|\le B$, $p\neq\beta$ and
	\begin{equation}\label{eq:inhom}
		0<|\delta qu+\beta-p|<H(u)^{-\varepsilon}|q|^{-d(u)-\varepsilon}.
	\end{equation}
\end{lemma}

\begin{proof}
	Let $K\subset\C$ be the Galois closure of $\Q(\Gamma,\delta,\beta)$ over $\Q$, with Galois group $G$. Fix a finite set of generators of $\Gamma$, and let $S\subset M_K$ consist of the archimedean places of $K$ and of the places $v$ with $|\gamma|_v\neq1$ for some generator $\gamma$. Then $S$ is finite, and every element of $\Gamma$ is an $S$-unit, that is, $\Gamma\subset\OS$.

	Suppose that there are infinitely many such triples. As $H(u)\ge1$ and $|q|\ge1$, \eqref{eq:inhom} gives $|\delta qu+\beta-p|<1$, so that $|p|\le|\delta|B+|\beta|+1$. Since $K$ has only finitely many subfields and $p$ takes only finitely many values, there is a subfield $k\subset K$, an integer $p_0\neq\beta$ and an infinite set $\Sigma$ of such triples with $\Q(u)=k$ and $p=p_0$ for all $s=(u,q,p)\in\Sigma$. Put $d:=[k:\Q]$, so that $d(u)=d$ on $\Sigma$, and
	\[
	\eta(s):=\delta qu+\beta-p_0\qquad(s\in\Sigma).
	\]

	As $p=p_0$ is fixed and $\Sigma$ is infinite, we can assume that the pairs $(u,q)$ are  pairwise distinct for $(u,q,p_0)\in\Sigma$. By Northcott's Theorem only finitely many $u\in k$ have bounded height, hence $H(u)|q|\to\infty$ along $\Sigma$. Since $|q|^{-d}\le1$, \eqref{eq:inhom} gives 
    \[|\eta(s)|<(H(u)|q|)^{-\varepsilon}\to0,\] hence $qu\to x_0=(p_0-\beta)/\delta$, and $x_0\neq0$ because $p_0\neq\beta$. Thus $|qu|\ge|x_0|/2$ for all but finitely many $s\in\Sigma$. Moreover, each value $c$ of $qu$ is taken only finitely often on $\Sigma$, otherwise $\eta(s)=\delta c+\beta-p_0$ would be a nonzero constant, which tends to $0$. Passing to an infinite subset of $\Sigma$, we may assume that the numbers $qu$ with $s\in\Sigma$ are pairwise distinct. As they lie in $k$, Northcott's Theorem gives $H(qu)\to\infty$ along $\Sigma$.

	Let $v_0$ be the place of $k$ induced by the inclusion $k\subset\C$, and put $n_0:=[k_{v_0}:\R]$. Let $v\in M_K$ lie above $v_0$; then $v\in S$, as $v$ is archimedean. Fix an embedding $\tau_v\in G$ which induces $v$ and restricts to identity on $k$. Hence $|x|_v=|\tau_v(x)|^{n_v/[K:\Q]}$ for $x\in K$, so that
	\begin{equation}\label{eq:tauv}
		|\tau_v^{-1}(y)|_v=|y|^{n_v/[K:\Q]}\qquad(y\in K).
	\end{equation}
	Moreover $\sum_{v\mid v_0}n_v=[K:k]\,n_0$. On $K^2$, with coordinates $X_1,X_2$, we define
	\[
	f_{v,1}=X_1,\qquad f_{v,2}=\bigl(\tau_v^{-1}(\beta)-p_0\bigr)X_1+\tau_v^{-1}(\delta)X_2\qquad\text{for}~v\mid v_0,
	\]
	and for other $v\in S$ define, $f_{v,1}=X_1$, $f_{v,2}=X_2$. For every $v\in S$ the forms $f_{v,1},f_{v,2}$ are linearly independent, as $\tau_v^{-1}(\delta)\neq0$.

	For $s\in\Sigma$ put $\bx_s=(1,qu)\in K^2$. As $qu\in k$ and $\tau_v^{-1}|_k=\mathrm{id}$, we have $f_{v,2}(\bx_s)=\tau_v^{-1}(\eta(s))$ for $v\mid v_0$. By~\eqref{eq:tauv} and since $[K:k]\,n_0/[K:\Q]=n_0/d$, we get
	\[
	\prod_{v\mid v_0}|f_{v,2}(\bx_s)|_v=|\eta(s)|^{n_0/d}\qquad\text{and}\qquad\prod_{v\mid v_0}|qu|_v=|qu|^{n_0/d}.
	\]
	Since $u$ is an $S$-unit, the product formula gives $\prod_{v\in S}|u|_v=1$; moreover $|q|_v\le1$ for non-archimedean $v$ and $\prod_{v\in\Minf}|q|_v=|q|$. Hence $\prod_{v\in S}|qu|_v\le|q|$, and therefore
	\[
	P(s):=\prod_{v\in S}\prod_{j=1}^2|f_{v,j}(\bx_s)|_v=|\eta(s)|^{n_0/d}\prod_{\substack{v\in S\\ v\nmid v_0}}|qu|_v\le|q|\Bigl(\frac{|\eta(s)|}{|qu|}\Bigr)^{n_0/d}.
	\]
	For all but finitely many $s\in\Sigma$ we have $|qu|\ge|x_0|/2$ and $n_0/d\ge1/d$
	\[
	P(s)\le|q|\Bigl(\frac{2}{|x_0|}\Bigr)^{n_0/d}\Bigl(H(u)^{-\varepsilon}|q|^{-d-\varepsilon}\Bigr)^{n_0/d}\le C_1\bigl(H(u)|q|\bigr)^{-\varepsilon/d},
	\]
	where $C_1=\max\{(2/|x_0|)^{1/d},(2/|x_0|)^{2/d}\}$. For $v\notin S$ we have $|u|_v=1$ and $|q|_v\le1$, so that $\|\bx_s\|_v=1$. Hence
	\[
	\prod_{v\in S}\|\bx_s\|_v=H(\bx_s)=H(qu)\le H(q)H(u)=|q|H(u),
	\]
	and therefore for $\varepsilon'=\varepsilon/(2d)$ 
	\[
	\prod_{v\in S}\prod_{j=1}^2\frac{|f_{v,j}(\bx_s)|_v}{\|\bx_s\|_v}=\frac{P(s)}{H(\bx_s)^2}\le C_1H(\bx_s)^{-2-\varepsilon/d}\le H(\bx_s)^{-2-\varepsilon'}
	\]
	for all but finitely many $s\in\Sigma$, since $H(\bx_s)=H(qu)\to\infty$. By the Subspace Theorem with $W=K^2$, the points $\bx_s$ lie in finitely many lines through $0$. A line through $0$ contains at most one point with first coordinate $1$, so $qu$ takes only finitely many values on $\Sigma$. This contradicts the fact that the numbers $qu$, $s\in\Sigma$, are pairwise distinct.
\end{proof}

	\begin{proof}[Proof of Theorem~\ref{thm:C}]
    We first note that Theorem~\ref{thm:C} implies the Theorem of Corvaja and Zannier. Indeed, let $(u,q)\in\Gamma\times\Z$ satisfy $|\delta qu|>1$, $\delta qu$ not pseudo-Pisot, and~\eqref{eq:CZ} then $q\neq0$. Let $p$ be an integer with
    \[|\delta qu-p|=\|\delta qu\|,\]
    Then $|\delta qu-p|\le1/2$, so that $|p|\ge|\delta qu|-1/2\ge1/2$; thus $(u,q,p)$ satisfies the conditions of Theorem~\ref{thm:C}, and finiteness of these triples implies finiteness of the pairs $(u,q)$.

	Let $(u,q,p)$ be as in Theorem~\ref{thm:C}. Since $H(u),|q|\ge1$, \eqref{eq:CZp} gives $0<|\delta qu-p|<1$. In particular $\delta qu\notin\Z$: otherwise $\delta qu=p$, contrary to $|\delta qu-p|>0$. Hence $0<\|\delta qu\|\le|\delta qu-p|$, and $(u,q)$ satisfies~\eqref{eq:CZ}.

	If $|\delta qu|>1$, the Theorem of Corvaja and Zannier shows that only finitely many pairs $(u,q)$ occur. For each such pair there are at most two integers $p$ with $|\delta qu-p|<1$, so only finitely many triples occur.

	If $|\delta qu|\le1$, then $|qu|\le1/|\delta|$, and Lemma~\ref{lem:bounded} with $\beta=0$ and $B=1/|\delta|$ applies, since $p\neq0=\beta$. It shows that only finitely many triples occur.
   \end{proof}
	
	\begin{lemma}\label{lem:xy}
		Let $x\in\Qbar$ and $p,q\in\Z\setminus\{0\}$ with $0<|x-p|<1$. Then $x$ and $pq/x$ are not both pseudo-Pisot.
	\end{lemma}
	\begin{proof}
		Note that $x\neq0$, since $|0-p|\ge1$. Suppose that $x$ is pseudo-Pisot. Then $x\notin\Q$: a rational pseudo-Pisot number is an integer, and an integer $x$ satisfies $|x-p|\in\Z$, contrary to $0<|x-p|<1$. Hence $x$ has a conjugate $\sigma(x)\neq x$, and $0<|\sigma(x)|<1$. Then $\sigma(pq/x)=pq/\sigma(x)$ is a conjugate of $pq/x$ different from $pq/x$, and $|pq/\sigma(x)|>|pq|\ge1$. Hence $pq/x$ is not pseudo-Pisot.
	\end{proof}

	\begin{lemma}\label{lem:transfer}
		Let $0<\varepsilon\le1$ and $\varepsilon'\le \varepsilon/(2D_\Gamma+2)$. For all but finitely many solutions $(u,q,p)\in\Gamma\times(\Z\setminus\{0\})^2$ of~\eqref{eq:E} we have
		\begin{equation}\label{eq:inverted}
			0<|\delta^{-1}pu^{-1}-q|<H(u^{-1})^{-\varepsilon'}\,|p|^{-d(u^{-1})-\varepsilon'}.
		\end{equation}
	\end{lemma}
 \begin{proof}
	Let $(u,q,p)\in\Gamma\times(\Z\setminus\{0\})^2$ satisfy~\eqref{eq:E}, and write $d=d(u)$. Recall that $H(u^{-1})=H(u)$ and $d(u^{-1})=d$. Since
	\[
	\delta^{-1}pu^{-1}-q=\frac{p-\delta qu}{\delta u},
	\]
	we have
	\begin{equation}\label{eq:invert-identity}
		|\delta^{-1}pu^{-1}-q|=\frac{|\delta qu-p|}{|\delta u|}>0.
	\end{equation}
	The right-hand side of~\eqref{eq:E} is at most $(H(u)|q|)^{-\varepsilon}$. Then for all solutions $(u,q,p)$ except finitely many we have  $|\delta qu-p|<\frac12$.

	We first show that
	\begin{equation}\label{eq:ybound}
		|\delta^{-1}pu^{-1}-q|<2^{d}\,H(u)^{-\varepsilon}|q|^{-\varepsilon}|p|^{-d}
		\qquad\text{and}\qquad
		|p|\le2|q|\max\{1,|\delta u|\}.
	\end{equation}
	If $|\delta u|\ge1$, then the minimum in~\eqref{eq:E} equals $|\delta u|^{-(d-1)}$, and $|p|<|q||\delta u|+\frac12\le2|q||\delta u|$. By~\eqref{eq:invert-identity} and~\eqref{eq:E},
	\[
	|\delta^{-1}pu^{-1}-q|<H(u)^{-\varepsilon}|q|^{-\varepsilon}\bigl(|q||\delta u|\bigr)^{-d}\le2^{d}H(u)^{-\varepsilon}|q|^{-\varepsilon}|p|^{-d}.
	\]
	If $|\delta u|<1$, then the minimum in~\eqref{eq:E} equals $1$. Moreover $|p|<|q|+\frac12$ which implies $|p|\le|q|$, and $|\delta qu|>|p|-\frac12\ge|p|/2$ hence $|\delta u|>|p|/(2|q|)$. By~\eqref{eq:invert-identity} and~\eqref{eq:E}, and since $|q|^{1-d}\le|p|^{1-d}$,
	\[
	|\delta^{-1}pu^{-1}-q|<\frac{2|q|}{|p|}\,H(u)^{-\varepsilon}|q|^{-d-\varepsilon}=2H(u)^{-\varepsilon}|q|^{-\varepsilon}|q|^{1-d}|p|^{-1}\le2^{d}H(u)^{-\varepsilon}|q|^{-\varepsilon}|p|^{-d}.
	\]
	This proves~\eqref{eq:ybound}.

	By~\eqref{eq:conjbound} and $d\le D_\Gamma$ we have $|\delta u|\le|\delta|H(u)^{D_\Gamma}$, so the second part of~\eqref{eq:ybound} gives $|p|\le2\max\{1,|\delta|\}\,|q|\,H(u)^{D_\Gamma}$. Hence from the first part of~\eqref{eq:ybound} we obtain
    \begin{eqnarray*}
        H(u)^{\varepsilon'}|p|^{d+\varepsilon'}|\delta^{-1}pu^{-1}-q|&<&H(u)^{\varepsilon'}|p|^{d}\Bigl(2\max\{1,|\delta|\}\,|q|\,H(u)^{D_\Gamma}\Bigr)^{\varepsilon'}2^{d}H(u)^{-\varepsilon}|q|^{-\varepsilon}|p|^{-d} \\
        &\le&C_3H(u)^{(D_\Gamma+1)\varepsilon'-\varepsilon}|q|^{\varepsilon'-\varepsilon},
    \end{eqnarray*}
	where $C_3=2^{D_\Gamma+1}\max\{1,|\delta|\}$, Since $(D_\Gamma+1)\varepsilon'\le \varepsilon/2$, we get
	\[
	H(u)^{\varepsilon'}|p|^{d+\varepsilon'}|\delta^{-1}pu^{-1}-q|<C_3\bigl(H(u)|q|\bigr)^{-\varepsilon/2}.
	\]
	If $H(u)|q|\ge C_3^{2/\varepsilon}$, the right-hand side is at most $1$, and together with~\eqref{eq:invert-identity} this gives~\eqref{eq:inverted}.

	By Northcott's Theorem, only finitely many pairs $(u,q)$ with $u\in\Gamma$ satisfy $H(u)|q|\le C_3^{2/\varepsilon}$, and for each of them only finitely many integers $p$ satisfy $|\delta qu-p|<1$. This proves the lemma.
\end{proof}

	\begin{proof}[Proof of Theorem~\ref{thm:E}]
		Making $\varepsilon$ smaller only weakens~\eqref{eq:E}, so we may assume that $\varepsilon\le1$. Suppose that~\eqref{eq:E} has infinitely many solutions $s=(u,q,p)$ with $p,q\neq0$. The right-hand side of~\eqref{eq:E} is at most that of~\eqref{eq:CZp}, so by Theorem~\ref{thm:C} the number $\delta qu$ is pseudo-Pisot for all but finitely many $s$. By Lemma~\ref{lem:transfer}, all but finitely many of the pairwise distinct triples $(u^{-1},p,q)\in\Gamma\times(\Z\setminus\{0\})\times(\Z\setminus\{0\})$ satisfy~\eqref{eq:CZp} for $(\delta^{-1},\varepsilon')$ in place of $(\delta,\varepsilon)$, with $q\neq0$ in the role of $p$. By Theorem~\ref{thm:C}, the number $\delta^{-1}pu^{-1}=pq/(\delta qu)$ is pseudo-Pisot for all but finitely many $s$. Since $0<|\delta qu-p|<1$ for all but finitely many $s$, this contradicts Lemma~\ref{lem:xy}, applied to $x=\delta qu$.
	\end{proof}
    
	The next proposition shows that the price in Theorem~\ref{thm:E} cannot be removed: for $d(u)=2$ the exponent $d(u)-1$ is optimal, and for $d(u)=d\ge3$ it cannot be lowered below $1/(d-1)$.

	\begin{proposition}\label{prop:kappa}
		Let $d\ge2$, let $K\subset\R$ be a totally real number field of degree $d$, and let $\Gamma=\cO_K^\times$ be its unit group. There are a constant $C>0$ and infinitely many Pisot units $u\in\Gamma$ with $d(u)=d$ and
		\[
		0<\|u\|\le C\,|u|^{-1/(d-1)}=C\,H(u)^{-d/(d-1)}.
		\]
		Consequently, for $0\le\kappa<1/(d-1)$ and $0<\varepsilon<d\,(1/(d-1)-\kappa)$, infinitely many $(u,p)\in\Gamma\times(\Z\setminus\{0\})$ with $d(u)=d$ satisfy $0<|u-p|<H(u)^{-\varepsilon}\min\{1,|u|^{-\kappa}\}$.
	\end{proposition}

	\begin{proof}
		Let $\sigma_1=\id,\sigma_2,\dots,\sigma_d$ be the embeddings of $K$ into $\R$, and put $\mathbf l(u):=(\log|\sigma_i(u)|)_{1\le i\le d}$ for $u\in\Gamma$. By Dirichlet's unit Theorem, $\mathbf l(\Gamma)$ is a lattice in the hyperplane $\{\bx\in\R^d:x_1+\dots+x_d=0\}$. Hence there is a constant $c_0>0$ such that every point of this hyperplane has distance at most $c_0$ from $\mathbf l(\Gamma)$ in the maximum norm. For $s\in\N$ the point $s(d-1,-1,\dots,-1)$ lies on the hyperplane, so there is $u_s\in\Gamma$ with $\|\mathbf l(u_s)-s(d-1,-1,\dots,-1)\|_\infty\le c_0$; replacing $u_s$ by $-u_s$ if necessary, we may assume that $u_s>0$. Let $s>c_0$. Then
		\[
		|\sigma_i(u_s)|\le e^{c_0-s}<1\quad(2\le i\le d),\qquad e^{(d-1)s-c_0}\le u_s\le e^{(d-1)s+c_0},
		\]
		so $u_s>1$. Thus $u_s$ is a unit and a real algebraic integer larger than $1$ whose other conjugates have absolute value smaller than $1$, that is, a Pisot unit. As $\sigma_i(u_s)\neq u_s$ for $i\ge2$, the number $u_s$ occurs only once among $\sigma_1(u_s),\dots,\sigma_d(u_s)$, which forces $d(u_s)=d$. Moreover $H(u_s)^d=\prod_i\max\{1,|\sigma_i(u_s)|\}=u_s$. Since $\Tr_{K/\Q}(u_s)\in\Z$, $u_s\notin\Z$ and $e^{-s}\le e^{c_0/(d-1)}u_s^{-1/(d-1)}$,
		\[
		0<\|u_s\|\le\bigl|u_s-\Tr_{K/\Q}(u_s)\bigr|=\Bigl|\sum_{i=2}^d\sigma_i(u_s)\Bigr|\le(d-1)e^{c_0-s}\le C\,u_s^{-1/(d-1)}
		\]
		with $C:=(d-1)e^{c_0d/(d-1)}$. As $u_s\to\infty$, infinitely many distinct $u_s$ arise. For the second assertion, let $p$ be the integer nearest to $u_s$; then $p\ge1$, and $H(u_s)^{-\varepsilon}\min\{1,u_s^{-\kappa}\}=u_s^{-\varepsilon/d-\kappa}$. Since $\varepsilon/d+\kappa<1/(d-1)$, this exceeds $C\,u_s^{-1/(d-1)}\ge|u_s-p|$ for all large $s$.
	\end{proof}

	\begin{proof}[Proof of Theorem~\ref{thm:F}]
		Suppose that $\theta$ is algebraic, and let $(w,A,B)$ satisfy~\eqref{eq:F}. Put $\delta:=\theta^{-1}$, $u:=w$, $q:=A$, $p:=B$ and $M:=\max\{|p|,|q|\}$, then
        \[\delta qu-p=-(B/\theta)\bigl(\theta-(A/B)w\bigr).\]
        Hence
		\[
		|\delta qu-p|=\frac{|B|}{|\theta|}\Bigl|\theta-\frac ABw\Bigr|<|\theta|^{-1}H(u)^{-\varepsilon}|q|^{-1}M^{-(d(u)-1)-\varepsilon}.
		\]
		Hence $|\delta qu-p|\le|\theta|^{-1}(H(u)M)^{-\varepsilon}$. By Northcott's Theorem only finitely many triples satisfy $H(u)M\le c$ for a given $c$, so we may assume that $H(u)M$ is large; in particular $|\delta qu-p|<1$. Then $|q|\,|\delta u|=|\delta qu|\le|p|+1\le2|p|$, hence $M\ge|p|\ge\frac12|q||\delta u|$, and also $M\ge|q|$. Therefore $M\ge\frac12|q|\max\{1,|\delta u|\}$, and
		\[
		|q|^{-1}M^{-(d(u)-1)}\le|q|^{-1}\Bigl(\frac{|q|}{2}\Bigr)^{-(d(u)-1)}\min\{1,|\delta u|^{-(d(u)-1)}\}\le2^{D_\Gamma}|q|^{-d(u)}\min\bigl\{1,|\delta u|^{-(d(u)-1)}\bigr\}.
		\]
		As $M\ge|q|$, we also have $M^{-\varepsilon}\le|q|^{-\varepsilon/2}M^{-\varepsilon/2}$. Altogether,
        \begin{eqnarray*}
        |\delta qu-p|& < & |\theta|^{-1}H(u)^{-\varepsilon}2^{D_\Gamma}|q|^{-d(u)}\min\{1,|\delta u|^{-(d(u)-1)}\}M^{-\varepsilon}\\
        &<&\frac{2^{D_\Gamma}}{|\theta|}\bigl(H(u)M\bigr)^{-\varepsilon/2}\cdot H(u)^{-\varepsilon/2}|q|^{-d(u)-\varepsilon/2}\min\bigl\{1,|\delta u|^{-(d(u)-1)}\bigr\}.
        \end{eqnarray*}
		When $H(u)M$ is large, the factor $2^{D_\Gamma}|\theta|^{-1}(H(u)M)^{-\varepsilon/2}$ is at most $1$, and $(u,q,p)$ satisfies~\eqref{eq:E} with $p,q\neq0$. As the triples are pairwise distinct, this contradicts Theorem~\ref{thm:E}.
	\end{proof}

	\section{Proofs of Applications}\label{sec:apps}
	\begin{proof}[Proof of Corollary~\ref{thm:G}]
		Suppose that $\theta$ is algebraic and let $\cN$ be the set of $N$ satisfying~\eqref{eq:G}. Put \[P_N:=(A_N/Q_N)U_N^{-1}\qquad \text{and}\qquad  M_N:=\max\{|A_N|,|Q_N|\}.\]
       Then
       \[\theta=P_NT_N.\] 
       Since $\sum_n|r_n/u_n-1|<\infty$, we have $T_N\to1$, hence $P_N\to\theta$.

		Suppose that $H(U_N)M_N$ is bounded on an infinite subset $\cN'\subset\cN$. By Northcott's Theorem, $U_N\in\Gamma$ takes only finitely many values on $\cN'$, and so do $A_N$ and $Q_N$; hence $P_N$ takes only finitely many values on $\cN'$. A sequence which takes only finitely many values and converges to $\theta$ is eventually equal to $\theta$; so $P_N=\theta$, that is, $T_N=1$, for all but finitely many $N\in\cN'$, contrary to~\eqref{eq:G}. Hence $H(U_N)M_N$ tends to infinity along $\cN$, and the triples $(U_N^{-1},A_N,Q_N)$, $N\in\cN$, take infinitely many values.

		For large $N\in\cN$ we have $|T_N|\ge\frac12$. Put $w:=U_N^{-1}$, so that $w\in\Gamma$, $H(w)=H(U_N)$ and $d(w)\le d_\Gamma$. Then
        \begin{eqnarray*}
        0<\Bigl|\theta-\frac{A_N}{Q_N}\,w\Bigr|&=&|P_N|\,|T_N-1|\\
        &=&\frac{|\theta|\,|T_N-1|}{|T_N|}\\
			&<&\frac{2|\theta|\,H(w)^{-\varepsilon}}{|A_NQ_N|}\,M_N^{-(d_\Gamma-1)-\varepsilon}\\
            &\le&\frac{2|\theta|\,H(w)^{-\varepsilon}}{|A_NQ_N|}\,M_N^{-(d(w)-1)-\varepsilon}.
        \end{eqnarray*}
		For large $N\in\cN$ we have $(H(w)M_N)^{\varepsilon/2}\ge2|\theta|$, and then the right-hand side is at most $H(w)^{-\varepsilon/2}|A_NQ_N|^{-1}M_N^{-(d(w)-1)-\varepsilon/2}$. Thus infinitely many distinct triples $(w,A_N,Q_N)$ satisfy~\eqref{eq:F} with $\varepsilon/2$ in place of $\varepsilon$, contrary to Theorem~\ref{thm:F}.
	\end{proof}

	\begin{lemma}\label{lem:tail}
		Let $\alpha>1$ be a real number, let $(a_n)_{n\ge1}$ be a strictly increasing sequence of positive integers and $(b_n)_{n\ge1}$ a non-decreasing sequence of positive integers, and put $B_n:=b_n\alpha^{a_n}$. Suppose that $B_n\notin\Z$ for infinitely many $n$. Then for every $N\ge0$ the product $T_N:=\displaystyle\prod_{n>N}\lfloor B_n\rfloor/B_n$ converges to a positive number, and
		\[
		0<1-T_N\le\frac{\alpha}{\alpha-1}\,B_{N+1}^{-1}.
		\]
	\end{lemma}

	\begin{proof}
		Put
        \[x_n=1-\frac{\lfloor B_n\rfloor}{B_n}.\]
        As $B_n\ge\alpha^{a_n}>1$, we have $\lfloor B_n\rfloor\ge1$, hence
        \[0\le x_n<B_n^{-1}<1.\] For $n>N$ we have $b_n\ge b_{N+1}$ and $a_n\ge a_{N+1}+(n-N-1)$, therefore
        \[B_n^{-1}\le b^{-1}_{N+1}\alpha^{-a_{N+1}-(n-N-1)}= B_{N+1}^{-1}\alpha^{-(n-N-1)}.\]
        Hence
		\[
		\sum_{n>N}x_n<\sum_{n>N}B_n^{-1}\le B_{N+1}^{-1}\sum_{k\ge0}\alpha^{-k}=\frac{\alpha}{\alpha-1}\,B_{N+1}^{-1}.
		\]
		In particular $\sum_nx_n<\infty$, so the product $T_N=\prod_{n>N}(1-x_n)$ of numbers in $(0,1]$ converges to a positive number, and $1-T_N\le\sum_{n>N}x_n$ by the inequality $\prod_k(1-x_k)\ge1-\sum_kx_k$, valid for $x_k\in[0,1]$. Finally, as $B_n\notin\Z$ for infinitely many $n$, there is $n>N$ with $x_n>0$, and then \[T_N=\prod_{n>N}(1-x_n)\le1-x_n<1.\]
        Hence
        \[0<1-T_N\le\frac{\alpha}{\alpha-1}B^{-1}_{N+1}\]
	\end{proof}

	\begin{proof}[Proof of Corollary~\ref{thm:D}]
		We apply Corollary~\ref{thm:G} with $\Gamma:=\langle\alpha\rangle$, $u_n:=\alpha^{a_n}$, $r_n:=\lfloor\alpha^{a_n}\rfloor$, $A_N:=r_1\cdots r_N$ and $Q_N:=1$, we have
        \[\sum_n\Bigl|\frac{r_n}{u_n}-1\Bigr|=\sum_n\Bigl|\frac{\lfloor\alpha^{a_n}\rfloor-\alpha^{a_n}}{\alpha^{a_n}}\Bigr|\le\sum_n\alpha^{-a_n}<\infty.\]
        Since $d_\Gamma\le d_\alpha$ as $\Gamma\subset\Q(\alpha)$, $U_N=\alpha^{s_N}$, and $H(U_N)=H(\alpha)^{s_N}$ and $1\le A_N\le\alpha^{s_N}$, we have for some $\varepsilon>0$ to be chosen later
        \begin{eqnarray*}
        H(U_N)^{-\varepsilon}\,|A_NQ_N|^{-1}\max\{|A_N|,|Q_N|\}^{-(d_\Gamma-1)-\varepsilon} & \ge & H(\alpha)^{-s_N\varepsilon}\alpha^{-s_N}\alpha^{-s_N(d_\Gamma-1)-\varepsilon s_N}\\
        &=& H(\alpha)^{-\varepsilon s_N}\alpha^{-(d_\Gamma+\varepsilon)s_N}\\
        &\ge & \alpha^{-d_\alpha s_N}\bigl(\alpha H(\alpha)\bigr)^{-\varepsilon s_N}.
        \end{eqnarray*}
		By~\eqref{eq:growthD} there are $\eta>0$ and infinitely many $N$ with $a_{N+1}\ge(d_\alpha+\eta)s_N$. Choose $\varepsilon>0$ with $\varepsilon\log(\alpha H(\alpha))\le(\eta/2)\log\alpha$, then
        \[H(U_N)^{-\varepsilon}\,|A_NQ_N|^{-1}\max\{|A_N|,|Q_N|\}^{-(d_\Gamma-1)-\varepsilon}\ge\alpha^{-(d_\alpha+\eta/2)s_N}.\]
         On the other hand, Lemma~\ref{lem:tail} with $b_n=1$ gives, for these $N$,
		\[
		0<1-T_N\le\frac{\alpha}{\alpha-1}\,\alpha^{-a_{N+1}}\le\frac{\alpha}{\alpha-1}\,\alpha^{-(d_\alpha+\eta)s_N},
		\]
		and this is smaller than $\alpha^{-(d_\alpha+\eta/2)s_N}$ when $N$ is large, since $s_N\to\infty$. Hence~\eqref{eq:G} holds for infinitely many $N$, and $\theta$ is transcendental by Corollary~\ref{thm:G}.
	\end{proof}

	The second assertion of Corollary~\ref{thm:D} follows from the next proposition, which extends~\cite[Theorem~3]{CH}, the case $N_0=1$, $a_1=1$ and $\alpha\alpha'=1$.

	\begin{proposition}\label{prop:sharp}
		Let $\alpha>1$ be a real quadratic unit with conjugate $\alpha'$, and put $L_k:=\alpha^k+\alpha'^k\in\Z$ for $k\ge0$. Let $(a_n)_{n\ge1}$ be positive integers and $N_0\ge1$ such that $a_{N+1}=2s_N$ for all $N\ge N_0$, and such that $s_{N_0}$ is even if $\alpha\alpha'=-1$. Then
		\[
		\prod_{n=1}^\infty\frac{\lfloor\alpha^{a_n}\rfloor}{\alpha^{a_n}}=\frac{\prod_{n\le N_0}\lfloor\alpha^{a_n}\rfloor}{L_{s_{N_0}}}\in\Q.
		\]
	\end{proposition}

	\begin{proof}
		We have $|\alpha'|=1/\alpha<1$, so $L_k>0$ for $k\ge1$. For $N\ge N_0$ we have 
        \[s_{N+1}=s_N+a_{N+1}=3s_N,\]
        so all $s_N$ with $N\ge N_0$ have the parity of $s_{N_0}$. If $\alpha\alpha'=-1$ then since $s_N$'s are even, hence $(\alpha\alpha')^{s_N}=1$. For $k\ge1$ we have $0<\alpha'^{2k}<1$ and $\alpha^{2k}=L_{2k}-\alpha'^{2k}$, hence \[\lfloor\alpha^{2k}\rfloor=L_{2k}-1.\] 
        Put \[\Pi_N:=\prod_{n\le N}\lfloor\alpha^{a_n}\rfloor\qquad \text{and} \qquad \kappa:=\frac{\Pi_{N_0}}{L_{s_{N_0}}}.\]
        We show by induction that $\Pi_N=\kappa L_{s_N}$ for $N\ge N_0$. This is clear for $N=N_0$. If it holds for some $N\ge N_0$, put $s:=s_N$. Since $(\alpha\alpha')^{s_N}=1$, we have $\alpha^{s_N}\alpha'^{2s_N}=\alpha'^{s_N}$ and $\alpha'^{s_N}\alpha^{2s_N}=\alpha^{s_N}$, hence $L_{s_N}L_{2s_N}=L_{3s_N}+L_{s_N}$, and
		\[
		\Pi_{N+1}=\Pi_N\lfloor\alpha^{2s_N}\rfloor=\kappa L_s(L_{2s_N}-1)=\kappa L_{3s_N}=\kappa L_{s_{N+1}}.
		\]
		Consequently $\Pi_N/\alpha^{s_N}=\kappa\bigl(1+(\alpha'/\alpha)^{s_N}\bigr)\to\kappa$ as $N\to\infty$, which is the assertion.
	\end{proof}

	\begin{proof}[Proof of the second assertion of Corollary~\ref{thm:D}]
		Let $\alpha>1$ be a quadratic unit, and let $(a_n)=(2,4,12,36,\dots)$ be the sequence with $a_1=2$ and $a_{N+1}=2s_N$ for $N\ge1$. It is strictly increasing, and $\alpha^{a_n}\notin\Z$ for all $n$, since $\alpha^k\neq\alpha'^k$ for $k\ge1$. Moreover $a_{N+1}/s_N=2$ for all $N$, and $s_1=2$ is even. By Proposition~\ref{prop:sharp} with $N_0=1$, the product $\prod_n\lfloor\alpha^{a_n}\rfloor/\alpha^{a_n}$ is rational. Hence, for every $c<2$, the condition $\limsup_Na_{N+1}/s_N>c$ does not imply transcendence.
	\end{proof}

	\begin{lemma}\label{lem:nu}
		Let $\alpha>1$ be a real algebraic number with $\nu(\alpha)<\infty$. Then $\alpha^n$ is a Pisot number if and only if $\nu(\alpha)$ divides $n$.
	\end{lemma}

	\begin{proof}
		If $\beta$ is a Pisot number and $k\ge1$, then $\beta^k$ is a Pisot number: it is an algebraic integer larger than $1$, and every conjugate $\sigma(\beta^k)\neq\beta^k$ satisfies $\sigma(\beta)\neq\beta$, hence $|\sigma(\beta^k)|=|\sigma(\beta)|^k<1$. So the set $\cP$ of $n\ge1$ for which $\alpha^n$ is a Pisot number is closed under taking multiples. Let $a,b\in\cP$ and $g:=\gcd(a,b)$, and write $g=xa+yb$ with $x,y\in\Z$. As $\alpha^a$ is an algebraic integer, so are $\alpha$ and $\alpha^g$, and $\alpha^g>1$. Let $\sigma$ be an embedding of $\Q(\alpha)$ into $\C$ with $\sigma(\alpha^g)\neq\alpha^g$. If we had $\sigma(\alpha)^a=\alpha^a$ and $\sigma(\alpha)^b=\alpha^b$, then $\sigma(\alpha)^g=\sigma(\alpha)^{xa}\sigma(\alpha)^{yb}=\alpha^g$ a contradiction. Hence $\sigma(\alpha^a)\neq\alpha^a$ or $\sigma(\alpha^b)\neq\alpha^b$; in the first case $|\sigma(\alpha)|^a<1$, in the second $|\sigma(\alpha)|^b<1$, and in both cases $|\sigma(\alpha^g)|<1$. Thus $g\in\cP$. Consequently, for $n\in\cP$ we have $\gcd(n,\nu(\alpha))\in\cP$, so $\gcd(n,\nu(\alpha))=\nu(\alpha)$ by the minimality of $\nu(\alpha)$, that is, $\nu(\alpha)\mid n$. The converse holds since $\cP$ is closed under taking multiples.
	\end{proof}

	\begin{proof}[Proof of Corollary~\ref{thm:Dthreshold}]
		Suppose that $\theta$ is algebraic. Put \[M_N:=\prod_{n\le N}\lfloor\alpha^{a_n}\rfloor\qquad \text{and}\qquad T_N:=\prod_{n>N}\frac{\lfloor\alpha^{a_n}\rfloor}{\alpha^{a_n}},\]
        then
        \[\theta=M_N\alpha^{-s_N}T_N\qquad \text{and}\qquad 1\le M_N\le\alpha^{s_N}.\] By Lemma~\ref{lem:tail} with $b_n=1$, we have
        \begin{eqnarray*}
        0<\bigl|\theta-M_N\alpha^{-s_N}\bigr|&=&M_N\alpha^{-s_N}(1-T_N)\\
        &\le&\frac{\alpha}{\alpha-1}\,\alpha^{-a_{N+1}}\\
        &\le& \frac{\alpha}{\alpha-1}\alpha^{-(1+\eta)s_N}\\
        &\le& \alpha^{-(1+\eta/2)s_N}
        \end{eqnarray*}
		For all large $N\in\cN$. Since $s_N$ is strictly increasing, the pairs $(M_N,s_N)$, $N\in\cN$, are infinitely many distinct pairs of positive integers $(p,N')$ with $0<|\theta-p\alpha^{-N'}|<\alpha^{-N'(1+\eta/2)}$. By the Theorem of Corvaja and Zannier with $q=1$, in the form~\cite[Theorem~CZ]{CH} for real algebraic numbers $\theta$ and $\alpha>1$, the number $\theta\alpha^{s_N}$ is pseudo-Pisot and $M_N=\Tr(\theta\alpha^{s_N})$ for all large $N\in\cN$. Moreover $|M_N-\theta\alpha^{s_N}|<\alpha^{-(\eta/2)s_N}=l^{s_N}$ with $l:=\alpha^{-\eta/2}\in(0,1)$. Hence~\cite[Lemmas~4 and~5]{CH}, applied with $\delta=\theta$ to the infinite set $\{s_N:N\in\cN\text{ large}\}$, give an integer $D_0\ge1$ and $h\in\Z$ such that $\alpha^{D_0}$ is a Pisot number and $s_N\equiv h\pmod{D_0}$ for all large $N\in\cN$. Then $\nu(\alpha)\le D_0<\infty$, and $\nu(\alpha)\mid D_0$ by Lemma~\ref{lem:nu}, so that $s_N\equiv h\pmod{\nu(\alpha)}$ for all large $N\in\cN$. This contradicts the hypothesis.

		Finally, suppose that no power of $\alpha$ is a Pisot number. Then $\nu(\alpha)=\infty$, and $\alpha^{a_n}\notin\Z$ for all $n$, since rational integers $\ge2$ are Pisot numbers. If $\limsup_Na_{N+1}/s_N>1$, then $\cN$ is infinite for some $\eta>0$, and $\theta$ is transcendental by the first part.
	\end{proof}

	The congruence condition in Corollary~\ref{thm:Dthreshold} cannot be omitted, as the following example shows.

	\begin{example}\label{ex:sqrtgamma}
		Let $\gamma:=2+\sqrt3$ and $\alpha:=\sqrt\gamma=(\sqrt6+\sqrt2)/2$. Then $\alpha$ is a root of $X^4-4X^2+1$, $\Q(\alpha)=\Q(\sqrt2,\sqrt3)$ and $d_\alpha=4$. The number $\alpha$ is not a Pisot number, as $-\alpha$ is a conjugate of $\alpha$, while $\alpha^2=\gamma$ is a Pisot unit; hence $\nu(\alpha)=2$. For $a_n=3^n$ we have $\alpha^{a_n}\notin\Q$, the numbers $s_N=(3^{N+1}-3)/2$ alternate in parity, and $a_{N+1}/s_N\to2$. Hence $\prod_n\lfloor\alpha^{3^n}\rfloor/\alpha^{3^n}$ is transcendental by Corollary~\ref{thm:Dthreshold} with $0<\eta<1$, while Corollary~\ref{thm:D} does not apply. On the other hand, for $a_1=2$ and $a_n=4\cdot3^{n-2}$ $(n\ge2)$, all $s_N=2\cdot3^{N-1}$ are even and $a_{N+1}/s_N=2$. Proposition~\ref{prop:sharp}, applied to $\gamma$ and the exponents $a_n/2=1,2,6,18,\dots$, gives $\prod_n\lfloor\alpha^{a_n}\rfloor/\alpha^{a_n}=\lfloor\gamma\rfloor/(\gamma+\gamma^{-1})=3/4$.
	\end{example}

	\begin{proof}[Proof of Corollary \ref{thm:multipliers}]
	We apply Corollary~\ref{thm:G} with
	\[
	\Gamma:=\langle\alpha\rangle,\qquad u_n:=\alpha^{a_n},\qquad r_n:=\frac{\lfloor B_n\rfloor}{b_n}.
	\]
	Since $B_n\ge\alpha^{a_n}>1$, we have $\lfloor B_n\rfloor\ge1$, so $r_n\in\Q^\times$ and $r_n/u_n=\lfloor B_n\rfloor/B_n$. Put
	\[
	A_N:=\prod_{n\le N}\lfloor B_n\rfloor,\qquad T_N:=\prod_{n>N}\frac{\lfloor B_n\rfloor}{B_n}.
	\]
	Then $r_1\cdots r_N=A_N/Q_N$ with $A_N,Q_N\in\Z\setminus\{0\}$, $U_N=u_1\cdots u_N=\alpha^{s_N}$, $H(U_N)=H(\alpha)^{s_N}$ and $d_\Gamma\le d_\alpha$. Moreover 
    \[\sum_n|r_n/u_n-1|\le\sum_{n}B_n^{-1}\le\sum_{n}\alpha^{-a_n}<\infty,\]
    as $(a_n)$ is strictly increasing. Thus the hypotheses of Corollary~\ref{thm:G} on $(u_n)$ and $(r_n)$ are satisfied, and $\theta=\prod_n\lfloor B_n\rfloor/B_n$.

	By Lemma~\ref{lem:tail},
	\begin{equation}\label{eq:mult-upper}
		0<|T_N-1|=1-T_N\le\frac{\alpha}{\alpha-1}\,B_{N+1}^{-1}.
	\end{equation}

	Next we bound the right-hand side of~\eqref{eq:G} from below. Since $1\le\lfloor B_n\rfloor\le B_n=b_n\alpha^{a_n}$, we have $1\le A_N\le Q_N\alpha^{s_N}$, hence
	\[
	A_NQ_N\le Q_N^2\alpha^{s_N}\qquad\text{and}\qquad\max\{A_N,Q_N\}\le Q_N\alpha^{s_N}.
	\]
	As $d_\Gamma\le d_\alpha$ and $\max\{A_N,Q_N\}\ge1$, the right-hand side of~\eqref{eq:G} is therefore at least
	\begin{equation}\label{eq:mult-lower}
		H(\alpha)^{-\varepsilon s_N}\,Q_N^{-2}\alpha^{-s_N}\,(Q_N\alpha^{s_N})^{-(d_\alpha-1)-\varepsilon}=H(\alpha)^{-\varepsilon s_N}\,Q_N^{-d_\alpha-1-\varepsilon}\,\alpha^{-(d_\alpha+\varepsilon)s_N}.
	\end{equation}

	Now choose $\varepsilon>0$ with
	\[
	\varepsilon\le\eta/2\qquad\text{and}\qquad\varepsilon\log H(\alpha)\le(\eta/4)\log\alpha.
	\]
	Let $N$ satisfy~\eqref{eq:mult}, that is, $B_{N+1}^{-1}\le Q_N^{-d_\alpha-1-\eta}\alpha^{-(d_\alpha+\eta)s_N}$. Dividing the bound in~\eqref{eq:mult-upper} by~\eqref{eq:mult-lower}, we obtain
	\[
	\frac{\alpha}{\alpha-1}\,Q_N^{\varepsilon-\eta}\,\alpha^{(\varepsilon-\eta)s_N}\,H(\alpha)^{\varepsilon s_N}\le\frac{\alpha}{\alpha-1}\,Q_N^{-\eta/2}\,\alpha^{-\eta s_N/2}\,\alpha^{\eta s_N/4}=\frac{\alpha}{\alpha-1}\,Q_N^{-\eta/2}\,\alpha^{-\eta s_N/4}.
	\]
	The right-hand side tends to $0$ as $N\to\infty$, since $Q_N\ge1$ and $s_N\to\infty$; so it is smaller than $1$ for all large $N$. Hence, for infinitely many $N$, the bound~\eqref{eq:mult-upper} is smaller than~\eqref{eq:mult-lower}, and~\eqref{eq:G} holds. By Corollary~\ref{thm:G}, the product $\prod_n\lfloor B_n\rfloor/B_n$ is transcendental.
\end{proof}

	For instance, let $\varphi:=(1+\sqrt5)/2$. Then the numbers
	\[
	\prod_{n\ge1}\frac{\lfloor n\varphi^{4^n}\rfloor}{n\varphi^{4^n}}\qquad\text{and}\qquad\prod_{n\ge1}\frac{\lfloor n\sqrt2^{\,5^n}\rfloor}{n\sqrt2^{\,5^n}}
	\]
	are transcendental. Indeed, in both cases $d_\alpha=2$, $B_n\notin\Z$ for all $n$ and $Q_N=N!$. Moreover $s_N<a_{N+1}/3$ in the first case and $s_N<a_{N+1}/4$ in the second, so that
	\[
	a_{N+1}-(2+\eta)s_N\ge(1-\eta)\,a_{N+1}/3\qquad(0<\eta<1),
	\]
	while $\log N!=O(N\log N)=o(a_{N+1})$. Hence~\eqref{eq:mult} holds for all large $N$. In the same way,
	\[
	\prod_{n\ge1}\frac{\lfloor n(\sqrt5+1)^{4^n}\rfloor}{n(\sqrt5+1)^{4^n}}
	\]
	is transcendental; here $(\sqrt5+1)^{m}=x_m+y_m\sqrt5$ with positive integers $x_m,y_m$, so that $B_n\notin\Z$. This is the case $k=4$ of~\cite[Theorem~1]{HKPS}, where the transcendence of $\prod_{n\ge1}\lfloor n(\sqrt5+1)^{k^n}\rfloor/(n(\sqrt5+1)^{k^n})$ is proved for $k>4$ and the cases $k=2,3$ are left open.

	\begin{proof}[Proof of Corollary \ref{cor:cantor}]
		For $N\ge1$ and $1\le j\le r$ write $W_N\theta_j=A_{j,N}+T_{j,N}$, where
		\[
		A_{j,N}:=\sum_{n\le N}\lfloor R_nx_j\rfloor\,\frac{W_N}{W_n}\in\Z,\qquad T_{j,N}=\frac{\lfloor R_{N+1}x_j\rfloor}{R_{N+1}}+\sum_{n\ge N+2}\frac{\lfloor R_nx_j\rfloor}{R_{N+1}\cdots R_n}.
		\]
		The first term of $T_{j,N}$ lies in $(x_j-1/R_{N+1},x_j]$. For $n\ge N+2$ the $n$-th term of the sum is smaller than $R_nx_j/(R_{N+1}\cdots R_n)<1/(R_{N+1}2^{n-N-2})$, since $R_n\ge2$; hence the sum lies in $[0,2/R_{N+1}]$. Consequently
		\[
		\bigl|W_N\theta_j-x_j-A_{j,N}\bigr|=|T_{j,N}-x_j|\le\frac2{R_{N+1}}.
		\]
		The left-hand side vanishes for at most one $N$. Indeed, if it vanished for $N<N'$, then $\theta_j(W_{N'}-W_N)=A_{j,N'}-A_{j,N}$ with $W_{N'}>W_N$, so $\theta_j\in\Q$ and $x_j=W_N\theta_j-A_{j,N}\in\Q$, which is not the case. Hence, for infinitely many $N$, namely those with $R_{N+1}\ge W_N^{1/r+\eta}$ and $W_N^{\eta/2}>2$ with at most $r$ exceptions,
		\[
		0<\bigl|\theta_jW_N-x_j-A_{j,N}\bigr|\le2W_N^{-1/r-\eta}<W_N^{-1/r-\eta/2}\qquad(1\le j\le r).
		\]
		Thus the pairwise distinct tuples $(u,q,p_1,\dots,p_r):=(1,W_N,A_{1,N},\dots,A_{r,N})$ satisfy~\eqref{eq:mainQ} with $\Gamma=\{1\}$, $\alpha_j=\theta_j$, $\beta_j=-x_j$ and $\eta/2$ in place of $\varepsilon$. If all $\theta_j$ were algebraic, this would contradict Theorem~\ref{thm:B}: condition~(B1) holds because $1,x_1,\dots,x_r$ are linearly independent over $\Q$, and condition~(B2) is not needed as $\Gamma\subset\{\pm1\}$.
	\end{proof}
	\section*{Acknowledgements}
	This problem was suggested to me by Prof. Veekesh Kumar in 2023. I am grateful to
	him for the suggestion and for his continuous encouragement to work on it. I
	also thank Prof. R.~Thangadurai for fruitful discussions.

\end{document}